\documentclass[11pt]{article}
\usepackage[margin=1in]{geometry}
\usepackage{setspace}
\usepackage[T1]{fontenc}
\usepackage{newtxtext,newtxmath}
\input{glyphtounicode}\pdfgentounicode=1
\usepackage{amsmath,array}
\usepackage{graphicx}
\usepackage[authoryear]{natbib}
\bibpunct[, ]{(}{)}{,}{a}{}{,}%
\usepackage{enumerate}
\usepackage{booktabs}
\usepackage[hidelinks]{hyperref}
\newtheorem{theorem}{Theorem}
\newtheorem{proposition}{Proposition}
\newtheorem{lemma}{Lemma}
\newtheorem{corollary}{Corollary}
\newtheorem{remark}{Remark}
\def\proof#1{\par\noindent\textit{#1}\ }
\def\endproof{\par}
\newcommand{\Halmos}{\hfill$\square$}
\begin{document}
\title{Depth Before Escalation: Self-Reported Risk Indicators, Under-Reporting, and the Design of Risk-Based Monitoring}
\author{Jinhyung Bae\thanks{Hankuk University of Foreign Studies, Seoul, Korea. Corresponding author: kevinbae2006@hufs.ac.kr}
\and Dagyo Hur\thanks{Hankuk University of Foreign Studies, Seoul, Korea.}}
\date{\today}
\maketitle
\begin{abstract}
Overseers---buyers auditing suppliers, regulators inspecting mines, sponsors monitoring clinical-trial sites---increasingly escalate scrutiny on indicators that units report themselves. A unit can avoid scrutiny by improving or by reporting fewer problems. In a model of a clinical-trial site that chooses quality effort and under-reporting, one signed design quantity decides, under a linear trigger, which response the overseer gets: the relief under-reporting buys on the indicator, net of the chance that verification or a low-report flag catches it. When it is nonpositive, the site never under-reports and stronger escalation never raises harm through site behavior. When positive, the site under-reports and escalation can backfire. The two remedies are not interchangeable: lowering the net relief through a flag on reported rates lowers the effort incentive one for one, whereas lowering it through verification depth raises it. Against nearly costless concealment, escalating before verification covers the net relief raises worst-case harm when concealment outweighs what escalated visits detect, so robust design deepens verification first. In calibration, escalation backfires in 3.7--5.5 percent of parameter sets under the main specification, and a planner who holds behavior fixed leaves a grid-bounded median of 22 percent more harm than one who anticipates the response.

\end{abstract}

\section{Introduction}\label{s:intro}

Many operations are run by independent units that a central organization must oversee: suppliers producing for a brand, hospitals and nursing homes reporting quality to regulators, mines reporting injuries, and investigator sites running a clinical trial for a sponsor. Exhaustive verification is expensive, so overseers have moved toward risk-based oversight: routine verification is thinned out, and intensive scrutiny is reserved for units whose risk indicators look unfavorable. Those indicators are often computed from data that the unit reports itself. Once escalation depends on reported problems, a unit can avoid it either by having fewer problems or by reporting fewer of them. Inflated or suppressed self-reports under such stakes are documented in nursing-home ratings \citep{han2018,sanghavi2020}, public health care \citep{bevan2006} and workplace injury records \citep{gao2009}.

We study this design problem where the shift is most explicit: the monitoring of clinical trials. Source data verification (SDV), the line-by-line comparison of case report forms with source documents, consumes roughly half of on-site monitoring time \citep{hamidi2024}, yet only about 1\% of entered data are changed through SDV or source data review \citep{sheetz2014}. Regulators have therefore endorsed risk-based monitoring \citep{fda2013,ich2025}, in which routine SDV is reduced and oversight is concentrated on sites whose key risk indicators (KRIs) look unfavorable. KRIs are used in 63\% of trials and reduced SDV in 56\% \citep{tufts2024}, and randomized comparisons find risk-adapted monitoring non-inferior to extensive on-site monitoring on major protocol outcomes \citep{brosteanu2017,klatte2021}. These comparisons measure what monitoring finds, not how sites respond to the way they are monitored. The inputs to a KRI---adverse event (AE) rates, query rates, protocol deviations---are reported by the site, and under-reporting of adverse events is a recurring inspection finding: among FDA investigator inspections with at least one citation of investigator obligations (21 CFR 312.60--312.69) in fiscal years 2009--2025, 6.6\% included a citation for failing to report adverse events to the sponsor (E-Companion~\ref{s:fda}). Indicator-based triggers also separate sites poorly. In a matched-pair study of three oncology trials, 88.1\% of sites visited because central triggers had fired had at least one new major or critical finding, against 81.0\% of matched sites that had not triggered; the trigger for a low serious-adverse-event rate fired too rarely to be evaluated, while the visits themselves uncovered unreported serious adverse events \citep{stenning2018}.

Our central result contrasts the two remedies a sponsor has against under-reporting. Deeper verification and a flag for implausibly low reports can each remove the incentive to under-report. But a flag computed from reported rates cannot tell a site that hides problems from a site that has fewer of them, so every unit of under-reporting incentive it removes also removes a unit of the incentive to improve; deeper verification removes the same unit while strengthening that incentive. The remaining results say when the under-reporting incentive is present, what it does to harm and to the evaluation of escalation, and how a sponsor should order the two instruments.

We model a site that chooses quality effort and under-reporting. Escalation to an intensive regime is triggered both by SDV findings during routine visits and by KRI signals; under-reporting lowers the KRI signal but can be caught by SDV or by a KRI that flags implausibly low reports. A signed design quantity $k_0$---the marginal reduction in the trigger from under-reporting, net of the marginal probability that SDV or a low-report flag catches it---governs the site's response (Theorem~\ref{t:sign}): $k_0>0$ implies under-reporting, while ruling it out requires a trigger that does not fall with under-reporting anywhere, which $k_0\le 0$ guarantees only when the trigger is linear in under-reporting. In the linear case $k_0=k=wq_0-w\psi_0-v_Ls$, where $w$ is the KRI weight, $q_0$ and $\psi_0$ are the KRI's sensitivities to reported problems and to under-reporting, and $v_Ls$ is SDV coverage. If $k\le 0$, the site never under-reports, and stronger escalation never raises harm through site behavior, even when entry into escalation responds to that behavior (Theorem~\ref{t:safe}). If $k>0$, the site under-reports at every escalation strength, under-reporting raises harm whenever an escalated site leaves no more harm than a normal one (Proposition~\ref{p:underrep}), and escalation can backfire (Proposition~\ref{p:value}).

These responses also bias the evaluation of escalation. An evaluation that holds the escalated share fixed overstates the value of weak escalation by an exact amount, which under-reporting enlarges (Corollary~\ref{c:entry}); one that holds behavior fixed understates it, the more so the better escalation deters (Proposition~\ref{p:paradox}).

The central contrast is Proposition~\ref{p:flag}: lowering $k$ by one unit through a flag on reported rates lowers the effort incentive by one unit, whereas lowering it through SDV depth raises the effort incentive by $\eta$ per unit. The contrast survives a flag measured against peers, under which the condition $k\le 0$ no longer rules out under-reporting while coverage $v_Ls\ge wq_0$ still does (Proposition~\ref{p:peer}), and when sites differ in how well the flag sees them, robust design escalates first where it works (Proposition~\ref{p:hetero}). The comparison is per unit of escalation strength and sets aside what each instrument costs. These results suggest a sequencing principle: attach consequences to KRI signals only once verification depth covers the net relief $w(q_0-\psi_0)$, and prefer depth to a reported-rate flag in getting there. Against a site that can under-report at no cost, the principle is a theorem for escalation itself, the extra visits that escalated sites receive (Proposition~\ref{p:depthfirst}): when concealment is harmful enough relative to what escalated visits detect, escalation before verification covers the net relief raises worst-case harm, escalation after it lowers harm, and a robust design deepens verification first. The principle identifies designs in which escalation cannot backfire through site behavior, not designs in which it will.

We calibrate a two-state dynamic version of the model to three published moments (Section~\ref{s:calib}). The threshold carries over: in none of the 2,300 calibrated design--parameter cells with positive KRI weight and $k\le 0$ (4,100 including cells with zero weight) did escalation backfire. The frequency of backfire is not robust: it is 3.7--5.5\% of calibrated parameter sets at the status quo under our main detection specification, against 30--40\% under an earlier specification run before we adopted the main one (E-Companion~\ref{s:record}), and escalation backfires in most of the few parameter sets that also match the observed rate of adverse-event under-reporting; we therefore emphasize the threshold. A planner who evaluates designs with behavior held fixed leaves a median of 22\% more harm than one who anticipates site responses, a figure bounded by the design grid. Because site-level monitoring data are held by sponsors, the public regulatory data in Section~\ref{s:msha} motivate the model rather than test it.

Our contribution is a design framework for indicator-triggered escalation: a condition on the levers an overseer controls that can be checked before a program is launched, results on how the value of escalation responds to site behavior and on how verification and flags compare as remedies, and a seeding procedure that can detect the under-reporting margin in historical data, though not certify its absence (Section~\ref{s:managerial}). The threshold itself is a first-order condition at zero under-reporting; what is new is its mapping onto design levers and what follows from that mapping. Section~\ref{s:lit} states how this differs from report-contingent audits, multitask gaming and audit evasion.

The practical message is to check, as a safeguard before relying on KRI-triggered escalation, that SDV coverage or a low-report flag offsets the relief that under-reporting buys, $v_Ls+w\psi_0\ge wq_0$, and to prefer coverage when the flag is computed from reported rates. Section~\ref{s:lit} reviews related work, Section~\ref{s:model} presents the model, Sections~\ref{s:sign} and \ref{s:backfire} give the analytic results, Section~\ref{s:remedies} compares verification depth with flags, Section~\ref{s:calib} the calibrated model, Section~\ref{s:msha} the public-data evidence, and Section~\ref{s:managerial} the managerial implications.

\section{Related literature}\label{s:lit}

\textit{Monitoring of clinical trials.} Work on trial monitoring is largely statistical or empirical. Acceptance sampling for SDV \citep{vandenbor2016}, central statistical monitoring \citep{venet2012}, and dynamic site-risk scores \citep{cragg2021} treat site data as exogenous. Empirical studies quantify the effect of SDV on error rates \citep{andersen2015,sheetz2014}, compare monitoring strategies in trials \citep{brosteanu2017,klatte2021}, test whether central triggers identify sites with problems \citep{stenning2018}, and assess whether KRI signals improve after sites are contacted \citep{deviron2023}. We add strategic sites and show how the monitoring design determines whether escalation induces effort or under-reporting.

\textit{Self-reporting, avoidance and audit design.} Report-contingent audits are classical in tax enforcement: audits triggered by low reports are optimal in \citet{reinganum1985,reinganum1986} and \citet{border1987}, and audits can combine reports with independent signals \citep{macho2002}. \citet{mookherjee1992} compare random monitoring with investigation triggered by evidence. \citet{kaplow1994} show that self-reporting is induced when reporting is sanctioned no more heavily than being caught, and \citet{malik1990} and \citet{innes2001} show that avoidance activities rise with enforcement intensity. Under costly state falsification the agent can misreport at a cost and the principal designs contracts around it \citep{lacker1989,crocker1998}; we take the reporting technology as given and ask how the trigger and verification shape the incentive to misreport. Our low-report flag $\psi$ is a reduced form of a report-contingent audit, and the condition $k\le 0$ has the flavor of the Kaplow--Shavell condition. In \citet{kaplow1994}, self-reporting is induced by sanctioning reports no more heavily than detected violations; here the incentive runs through an escalation trigger whose indicator fires both on reported problems and, through a flag, on implausible silence, and the sign of $k$ yields a safe region in which escalation can be strengthened without the risk that site behavior makes it backfire.

\textit{Gaming of performance measures.} When an agent can raise a measure either by productive effort or by manipulating it, incentives tied to the measure can induce the wrong activity \citep{holmstrom1991,baker1992}, and classifiers and scoring rules face the same tension between inducing improvement and inducing gaming \citep{kleinberg2020,frankel2019}. In \citet{holmstrom1991}, rewarding a measurable task diverts effort from an unmeasured one; we show that the overseer's remedy for manipulation, a flag on reported rates, itself taxes the productive response one for one, whereas verification does not. \citet{frankel2019} show that gaming muddles what a signal reveals and that a receiver can gain by committing to underweight it; here the overseer can also change the sign of the gaming incentive through verification and a flag, and the object is harm under escalation rather than the information in the signal. In health care, hospitals shift reported diagnoses toward better-paid codes when reimbursement rewards it \citep{dafny2005}.

\textit{Inspection and audits in operations.} In \citet{plambeck2016}, a buyer's audit can backfire because the supplier evades it, depending on the convexity of the supplier's hiding cost; here backfire depends on how the escalation trigger is designed, and verification depth is the lever that removes it. \citet{babich2012} compare deferred payment and inspection as defenses against supplier adulteration. \citet{kim2024} study inspection policy when an agent chooses effort and inspections correct errors, without self-reporting or under-reporting. \citet{chen2020} derive optimal monitoring schedules in dynamic contracts. Inspection games are surveyed by \citet{avenhaus2002}. Escalation between enforcement groups as a source of leverage goes back to \citet{harrington1988}; when audit capacity is limited, detection depends on how many others are caught \citep{bassetto2008,eeckhout2010}, which relates to our endogenous escalated share. Empirically, gaming of self-reported quality measures has been documented in nursing homes \citep{han2018,sanghavi2020} and public health care \citep{bevan2006}; third-party auditors paid by the firms they audit report falsely \citep{duflo2013}; inspection scheduling biases quality assessments \citep{ibanez2020}; and inspections improve workplace safety \citep{li2019}.

\section{Model}\label{s:model}

A sponsor monitors a large number of investigator sites. Each site is either in the normal state or in an escalated state with intensive oversight. We present a stationary reduced form that admits exact analysis; Section~\ref{s:calib} solves a dynamic two-state version numerically.

\textit{Monitoring design.} In the normal state a site receives routine visits at rate $v_L$; during a visit a fraction $s\in(0,1]$ of data points is source-verified (SDV depth). In the escalated state visits occur at rate $v_H>v_L$. A KRI computed from site-reported data enters the escalation decision with weight $w\in[0,1]$. In practice a monitor or central review team decides whether a signal leads to escalation, so $w$ can be read as the probability that a fired KRI signal is acted on; $w=0$ means that signals are reviewed but never escalated, and $w=1$ that every signal escalates.

\textit{Site behavior.} In the normal state the site chooses quality effort $e\in[0,1]$ and under-reporting $g\in[0,1]$, the extent to which problems (for example, adverse events) are left unreported. Under-reporting need not be deliberate: an event may be withheld on purpose or missed because recording is lax, and the model treats both in the same way, since only the share of problems left out of the record enters the analysis. Effort removes a fraction $\theta\in(0,1)$ of problems at full effort; let $u(e)=1-\theta e\in(0,1]$ denote the residual problem share.

\textit{Escalation trigger.} A normal-state site is escalated with probability
\begin{equation}\label{e:d}
d(e,g)=u(e)\,\big[m+D(g)\big],
\end{equation}
where $m=v_Ls\eta$ is the probability that SDV detects residual errors, with $\eta>0$ SDV's detection rate for residual errors relative to its rate for unreported problems, and $D(g)$ collects the channels that depend on under-reporting. In the linear specification,
\begin{equation}\label{e:D}
D(g)=n(1-g)+(\sigma+\psi)g = n-kg,\qquad k\equiv n-\psi-\sigma,
\end{equation}
with $n=wq_0$ the probability that the KRI fires on reported problems, $\sigma=v_Ls$ the probability that SDV catches unreported problems, and $\psi=w\psi_0$ the probability that the KRI flags implausibly low reporting. Thus $k$ is the net reduction in the trigger from under-reporting one unit: a KRI-relief term minus two detection terms. Detection of under-reporting scales with the residual problem share $u$, because a site with fewer residual problems has fewer problems to leave unreported.

\textit{Site objective.} Escalation imposes a burden $\Delta=\kappa(v_H-v_L)(1+\gamma_bs)$, proportional to the extra scrutiny, where $\kappa>0$ is the burden of an extra visit and $\gamma_b\ge 0$ its increase with SDV depth. In the normal state the site minimizes
\begin{equation}\label{e:site}
\frac{c_e}{2}e^2+\frac{c_g}{2}g^2+\lambda\, d(e,g),\qquad \lambda=\beta\Delta,
\end{equation}
over $[0,1]^2$, where $c_e,c_g>0$ and $\beta\in(0,1)$ discounts the future burden. We call $\lambda$ the escalation strength. Behavior in the escalated state, characterized by effort $e_H$, is held fixed in the analysis.

\textit{Harm.} A normal site leaves residual harm $A=A_0\,(u+hg)$ with $A_0=p_0(1-v_Ls)$, where $p_0>0$ is the baseline problem rate and $h>0$ weights the harm of an unreported problem. An escalated site leaves $B=p_0(1-\theta e_H)(1-v_Hs)$. Escalated sites return to the normal state with probability $\rho\in(0,1]$, so the stationary escalated share is $\pi=d/(d+\rho)$, and total harm is
\begin{equation}\label{e:H}
H=(1-\pi)A+\pi B.
\end{equation}
The harm of under-reporting, $A_0hg$, does not scale with $u$: $h$ measures the harm of incomplete safety reporting (for example, safety signals the sponsor's review cannot see), which depends on how much is left unreported rather than on the residual error rate. E-Companion~\ref{s:extra} states which results change if it scales with $u$.
We vary escalation strength $\lambda$ through $\beta$ or $\kappa$, holding $B$ and $\rho$ fixed; the direct effect of $v_H$ on $B$ is mechanical and always reduces harm. We assume $m+n>0$, so that the trigger responds to residual problems, $m+\max\{n,\psi+\sigma\}\le 1$ so that $d\le 1$, and $v_Hs\le 1$.

\textit{Mechanical versus behavioral evaluation.} The \emph{mechanical} effect of a design change holds $(e,g)$ fixed and recomputes $\pi$; the \emph{behavioral} effect lets the site re-optimize. A sponsor who evaluates monitoring by its mechanical effect is the benchmark against which we measure the value of anticipating site responses.

Table~\ref{tab:notation} summarizes the notation. Three features of the model deserve comment. First, the trigger is two-sided: the same indicator that fires on reported problems can also fire on implausible silence, through $\psi$. Many central monitoring systems compare each site's AE rate with those of other sites and flag rates that are too low as well as too high \citep{venet2012,deviron2023}; $\psi_0$ measures how well such a flag detects under-reporting. Second, verification does double duty: an SDV visit both corrects residual errors (through $m$ and the factor $1-v_Ls$ in harm) and uncovers under-reporting (through $\sigma$). Third, detection of under-reporting scales with the residual problem share $u$, so a site that exerts more effort has fewer problems to leave unreported and less to lose from being caught. We return to the alternative in which detection does not scale with $u$ in Section~\ref{s:calib}.

\begin{table}[t]
\centering
\caption{Notation.}\label{tab:notation}
\begin{tabular}{ll}
\toprule
Symbol & Meaning \\
\midrule
$v_L,\ v_H$ & routine and escalated visit rates \\
$s$ & SDV depth (share of data points verified per visit) \\
$w$ & weight of the KRI in the escalation decision \\
$e,\ g$ & site quality effort and under-reporting, in $[0,1]$ \\
$\theta$ & share of problems removed at full effort; $u=1-\theta e$ \\
$\eta$ & relative detection rate of SDV for residual errors; $m=v_Ls\eta$ \\
$q_0$ & KRI sensitivity to reported problems; $n=wq_0$ \\
$\psi_0$ & KRI sensitivity to under-reporting (low-report flag); $\psi=w\psi_0$ \\
$\sigma=v_Ls$ & probability that SDV uncovers unreported problems \\
$k=n-\psi-\sigma$ & net trigger relief from under-reporting \\
$d$ & escalation probability of a normal site, equation \eqref{e:d} \\
$\Delta,\ \lambda=\beta\Delta$ & burden of escalation and escalation strength \\
$c_e,\ c_g$ & cost parameters of effort and under-reporting \\
$h$ & harm weight of an unreported problem \\
$\rho$ & return probability from the escalated state \\
$\pi=d/(d+\rho)$ & stationary escalated share \\
$A,\ B,\ H$ & harm of a normal site, of an escalated site, and total harm \\
\bottomrule
\end{tabular}
\end{table}

\section{When does escalation breed under-reporting?}\label{s:sign}

\begin{theorem}[Under-reporting threshold]\label{t:sign}
Let $D$ be continuously differentiable on $[0,1]$ and $k_0\equiv -D'(0)$.
\begin{enumerate}[(a)]
\item If $D$ is nondecreasing on $[0,1]$, then $g^*=0$ for every $\lambda>0$.
\item If $k_0>0$, then every minimizer of \eqref{e:site} has $g^*>0$, for every $\lambda>0$.
\end{enumerate}
In the linear specification \eqref{e:D}, $k_0=k$, and under-reporting arises if and only if $k>0$.
\end{theorem}

The proof (E-Companion~\ref{s:pf1}) holds $e$ fixed and studies the problem in $g$, whose objective is $c_gg^2/2+\lambda u\,D(g)$ with $u>0$. No joint convexity is needed. The theorem has three implications. Under-reporting is governed by a margin at zero under-reporting, not by average detection rates: with concave detection that has a finite slope at zero, or with convex low-report flags, a linear approximation of $k$ misclassifies whether under-reporting occurs (in 17.5\% of the random parameter draws of the numerical checks in Table~\ref{tab:checks}, E-Companion~\ref{s:checks}). In the base model the threshold does not depend on $\lambda$: a stronger escalation threat cannot eliminate under-reporting when $k>0$ (Remark~\ref{r:sanction} adds direct sanctions), although the level $g^*(\lambda)$ can be nonmonotone. And the threshold is a design object. In the linear case,
\begin{equation}\label{e:safe}
k\le 0 \iff v_Ls+w\psi_0\ \ge\ wq_0,
\end{equation}
so under-reporting is ruled out by enough SDV coverage relative to the KRI relief $wq_0$, or by a KRI that flags implausibly low reporting ($\psi_0\ge q_0$), in which case the condition holds at any depth.

\begin{remark}[Direct sanctions]\label{r:sanction}
In the model, detected under-reporting is punished only through escalation. If a site also bears a direct sanction $\Phi>0$ whenever SDV uncovers under-reporting, its objective gains the term $\Phi\sigma ug$, and the right derivative in $g$ at zero becomes $u(\Phi\sigma-\lambda k)$ in the linear case. Under-reporting then arises if and only if $\lambda k>\Phi\sigma$: the threshold depends on escalation strength, and a stronger escalation threat widens the under-reporting region when $k>0$. The condition $k\le 0$ still rules out under-reporting at every $\lambda$. We keep $\Phi=0$ because sponsors rarely sanction sites directly, short of closing them; regulatory sanctions such as warning letters follow inspections rather than routine monitoring.
\end{remark}

\begin{remark}[Several indicators]\label{r:multi}
Monitoring programs typically use several KRIs. If indicator $j$ enters with weight $w_j$, fires on reported problems with probability $q_j$ and on under-reporting with probability $\psi_j$, then $D(g)=\sum_j w_j[q_j(1-g)+\psi_jg]+\sigma g$ and Theorem~\ref{t:sign} applies with
\[
k=\sum_j w_j(q_j-\psi_j)-v_Ls.
\]
Here $\psi_j$ is the unweighted sensitivity, so with one indicator $w_j\psi_j=w\psi_0=\psi$. Indicators that do not respond to under-reporting (for example, query rates or data-entry delays when the unreported problem is an event left out of the record) enter the trigger like $m$, through a term proportional to $u$ that does not depend on $g$; they raise the incentive for effort but do not enter $k$. Adding such indicators therefore does not move a design toward the under-reporting region, whereas adding weight to an indicator computed from reported events does, unless it carries its own low-report flag.
\end{remark}

\begin{theorem}[Safe region]\label{t:safe}
Suppose $k\le 0$. Then $g^*=0$ and $e^*(\lambda)=\min\{1,\lambda\theta(m+n)/c_e\}$, and total harm $H(\lambda)$ in \eqref{e:H}, with the escalated share $\pi$ responding to behavior, is continuous and nonincreasing in $\lambda$; it is strictly decreasing on $(0,c_e/(\theta(m+n)))$. The same holds for total harm with $\pi$ held fixed.
\end{theorem}

When $k\le 0$ the model reduces to an effort-only model, in which effort lowers total harm even though it also lowers the share of sites under intensive oversight: $\partial H/\partial e=-\rho\theta[A_0\rho+(m+n)B]/(d+\rho)^2<0$ (E-Companion~\ref{s:pf2}). The safe region therefore survives the concern that better behavior keeps sites out of the regime in which problems are most likely caught.

\subsection{An illustration}

\begin{figure}[t]
\centering
\includegraphics[width=\textwidth]{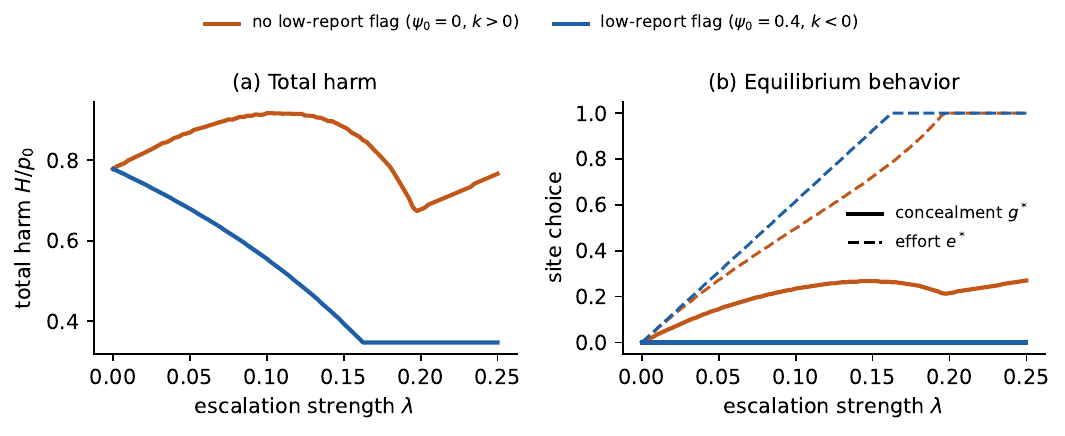}
\caption{Total harm and site behavior as escalation strength rises, for two designs that differ only in the low-report flag $\psi_0$. Panel (a): total harm relative to the baseline problem rate, with the escalated share responding to behavior. Panel (b): equilibrium effort (dashed) and under-reporting (solid). Parameters are given in the text.}\label{fig:example}
\end{figure}

Figure~\ref{fig:example} illustrates the two theorems with one parameter set: $\theta=0.7$, $v_L=0.2$, $s=0.2$, $\eta=1$, $w=1$, $q_0=0.4$, $c_e=0.05$, $c_g=0.1$, $h=2$, $\rho=0.5$, $v_H=0.6$ and $e_H=0.5$. The two designs differ only in whether the KRI flags low reporting. Without the flag ($\psi_0=0$), $k=0.36>0$; with it ($\psi_0=0.4$), $k=-0.04\le 0$. Both have SDV coverage $v_Ls=0.04$, well below the KRI relief $wq_0=0.4$.

With the flag, the site never under-reports, effort rises linearly in $\lambda$ until it reaches its upper bound at $\lambda\approx 0.16$, and total harm falls by 55\% before it levels off, as Theorem~\ref{t:safe} requires. Without the flag, the site under-reports at every $\lambda>0$, and total harm first rises, by 18\% at $\lambda\approx 0.10$. It then falls as effort catches up, and rises again once effort is at its bound and under-reporting keeps growing; beyond the plotted range the increase continues, to 83\% above harm at $\lambda=0$ when $\lambda=0.6$. Escalation is beneficial over some range of strengths and harmful over others, so evaluating it at one strength says little about the next. In this specification the low-report flag removes the ambiguity at no cost in SDV. Section~\ref{s:remedies} shows that this flag is optimistic: a flag computed from reported rates, as real flags are, is much weaker.

\section{Under-reporting, backfire, and complementarity}\label{s:backfire}

When $k>0$, under-reporting is present at every escalation strength. Its effect on harm is unambiguous under a mild condition.

\begin{proposition}[Under-reporting is harmful when escalation is protective]\label{p:underrep}
For any $(e,g)$,
\[
\frac{\partial H}{\partial g}=\frac{\rho}{(d+\rho)^2}\Big[(d+\rho)A_0h+(A-B)\,u\,k\Big].
\]
If $k>0$ and $B\le A$ at the point of evaluation, then $\partial H/\partial g>0$.
\end{proposition}

Under-reporting raises harm through two channels: unreported problems are harmful, and under-reporting suppresses escalation, keeping sites out of the better-verified state. The condition $B\le A$ says that an escalated site leaves no more residual harm than a normal one, which holds whenever escalated effort is at least normal effort. Effort itself can raise harm when under-reporting is present, because more effort also lowers escalation: $\partial H/\partial e=-\rho\theta[A_0(\rho-hgc)+cB]/(d+\rho)^2$ with $c=m+n-kg$ (which equals $m+\psi+\sigma$ at $g=1$), which is positive only when $hgc$ is large (in our checks, at 0.2\% of equilibria).

To characterize the value of escalation capacity, let $a=m+n$ and define the behavioral value of escalation at weak incentives as $V^\pi(0^+)\equiv -\,\mathrm{d}H/\mathrm{d}\lambda\,|_{\lambda\to 0^+}$.

\begin{proposition}[Value of escalation capacity]\label{p:value}
Suppose $k>0$. Then
\[
V^\pi(0^+)=\frac{\rho}{(a+\rho)^2}\left\{\frac{\theta^2a\,[A_0\rho+aB]}{c_e}-\frac{k\,[(a+\rho)A_0h+(A_0-B)k]}{c_g}\right\}.
\]
Escalation backfires at weak incentives, $H(\lambda)>H(0)$ for small $\lambda>0$, if the braces are negative.
\end{proposition}

The first term is the effort channel, the second the under-reporting channel. As $\rho\to\infty$ (a formal benchmark, since $\rho\le 1$ in the model), so that $\pi\to 0$, $V^\pi(0^+)/A_0\to \theta^2a/c_e-hk/c_g$, the $\pi=0$ benchmark. Comparing the two isolates the role of endogenous entry into escalation.

\begin{corollary}[Endogenous entry enlarges the backfire region]\label{c:entry}
Suppose $k>0$. Let $\pi_0=a/(a+\rho)$ be the escalated share as $\lambda\to 0^+$, and let $V_{\mathrm{fix}}(0^+)=(1-\pi_0)A_0[\theta^2a/c_e-hk/c_g]$ be the value of escalation when the escalated share is held at $\pi_0$. Then
\[
V^\pi(0^+)-V_{\mathrm{fix}}(0^+)=-\frac{\rho\,(A_0-B)}{(a+\rho)^2}\left(\frac{\theta^2a^2}{c_e}+\frac{k^2}{c_g}\right),
\]
which is strictly negative, because $v_H>v_L$ and $s>0$ imply $B<A_0$. Hence the set of designs in which escalation backfires at weak incentives contains the set identified by the fixed-$\pi$ analysis.
\end{corollary}

Both forces reduce the value of escalation capacity once entry responds to behavior: induced effort reduces the time sites spend in the better-verified state, and under-reporting suppresses escalation directly. The effort term is present whether or not the site under-reports: for $k\le 0$ the same algebra, with $V_{\mathrm{fix}}$ now lacking the $hk$ term because $g^*=0$, gives $-\rho\theta^2a^2(A_0-B)/[c_e(a+\rho)^2]<0$, so a fixed-$\pi$ evaluation always overstates the value of weak escalation, and under-reporting adds the second term, proportional to $k^2$. This does not contradict Proposition~\ref{p:paradox} below: there the benchmark freezes behavior, whereas here it freezes only the escalated share and lets behavior respond. The result is local: it compares the two values at $\lambda\to 0^+$ and does not order the backfire sets at larger $\lambda$.

\textit{Depth and escalation: a local complementarity.} In the fixed-$\pi$ benchmark the bracket $\mathcal{B}=\theta^2a/c_e-hk/c_g$ rises with depth, $\partial\mathcal{B}/\partial s=v_L[\theta^2\eta/c_e+h/c_g]>0$, because depth raises the detection of errors and lowers the under-reporting incentive; heavier KRI weight has the opposite tendency when under-reporting is cheap or harmful relative to effort. The full value of escalation need not rise with depth (E-Companion~\ref{s:extra}), but in the calibrated model its median rises with depth at every KRI weight.

\textit{Mechanical evaluation undervalues escalation.} In the safe region, effort responds to escalation capacity, and a mechanical evaluation misses this response. Define $R_{v_H}$ as the ratio of the behavioral to the mechanical effect of $v_H$ on total harm.

\begin{proposition}[Success paradox]\label{p:paradox}
Suppose $k\le 0$, $s>0$, $\theta e_H<1$, and $e^*\in(0,1)$. Then $R_{v_H}>1$. Moreover, stronger deterrence (larger $\kappa$, with $e^*<1$) strictly lowers the escalated share $\pi$ and strictly raises $R_{v_H}$.
\end{proposition}

The proposition is stated for the linear specification \eqref{e:D}; the proof is in E-Companion~\ref{s:pf4}. The better escalation deters, the fewer sites are escalated, and the more a mechanical evaluation---which sees only the shrinking escalated population---understates what escalation capacity is worth. A sponsor who judges escalation by how many problems escalated sites reveal will be tempted to cut it exactly when it works best.

\textit{Depth before escalation.} The results so far take the design as given. To ask how a sponsor should choose it when the cost of under-reporting is unknown, let the sponsor choose SDV depth $s$ and the visit rate of escalated sites $v_H$, and let $e_H=0$, so that $v_H=v_L$ means no escalation: $\lambda=0$, and escalated sites are treated exactly like normal ones, so harm is that with no escalated state. The burden on the site is that of the escalated visits themselves, so no escalation imposes none. The sponsor knows every parameter except $c_g$, which lies in a set $\Gamma\subset(0,\infty)$, and evaluates a design by its worst-case harm, the supremum of $H$ over $c_g\in\Gamma$ and over all site minimizers. Let $s_0=w(q_0-\psi_0)/v_L$, the depth at which $k=0$, and $c=m+\psi+\sigma$. The proposition also covers the reported-rate flag \eqref{e:dflag} introduced in Section~\ref{s:flag}.

\begin{proposition}[Depth before escalation]\label{p:depthfirst}
Under \eqref{e:D} or \eqref{e:dflag}, let $e_H=0$, fix $w$, and let the sponsor choose $s\in[s_{\min},s_{\max}]\subset(0,1]$ and $v_H\in[v_L,\bar v]$, with $v_L<\bar v\le\min\{1,1/s_{\max}\}$ and the standing assumptions at every depth. Designs satisfy $\mathrm{Cost}(s,v_H)\le K$, where $\mathrm{Cost}(s,v_L)\le\mathrm{Cost}(s,v_H)$, $\mathrm{Cost}(\cdot,v_L)$ is continuous and $\mathrm{Cost}(s_{\min},v_L)\le K$; let $s_K=\max\{s:\mathrm{Cost}(s,v_L)\le K\}$. Let $\Omega=c(a+\rho-\rho\theta)$ under \eqref{e:D} and $\Omega=c(a+\rho)-\rho\theta(m+\sigma)$ under \eqref{e:dflag}; $a$, $c$ and $\Omega$ depend on the depth $s$. Suppose that $\inf\Gamma=0$ and, if $k(s_{\min})>0$, that the condition
\begin{equation}\label{e:detect}
\rho\,(h-\theta)\,(a+\rho)\,(1-v_Ls)\ >\ (\bar v-v_L)\,s\,\Omega
\end{equation}
holds at depth $s=\tilde s=\min\{s_0,s_{\max}\}$; it does if $\rho(1-v_Ls)(h-\theta)\ge a(\bar v-v_L)s$ at $s=\tilde s$.
\begin{enumerate}[(a)]
\item At every depth with $k(s)>0$, every escalation $v_H\in(v_L,\bar v]$ raises worst-case harm above that of no escalation.
\item At every depth with $k(s)\le 0$, worst-case harm does not depend on $\Gamma$ and is strictly decreasing in $v_H$.
\item If no affordable depth has $k\le 0$ ($s_0>s_K$), the unique robust optimum is $(s_K,v_L)$: all depth and no escalation. Otherwise every robust optimum has $k(s^*)\le 0$, and one exists if $\mathrm{Cost}$ is lower semicontinuous.
\end{enumerate}
\end{proposition}

The budget class covers escalated visits that are charged, that are not charged, and the behavior-dependent spend of the calibrated model; the proof, a version for $e_H>0$, and a version in which the sponsor also chooses the KRI weight are in E-Companion~\ref{s:pfdesign}. Condition \eqref{e:detect} requires concealment to be harmful enough relative to what escalated visits detect directly. In the calibrated model at the status-quo depth it holds in 83--84\% of the parameter sets with $k>0$; where it fails, mainly because hiding a problem does less harm than effort removes ($h<\theta$), escalation can be worth its cost in under-reporting (E-Companion~\ref{s:extra}). The proposition is a guarantee against the cheapest concealment, not a prediction of backfire: at the calibrated costs, escalation still lowers harm in 85--88\% of the parameter sets with $k>0$. At a known cost of under-reporting the threshold need not hold (Proposition~\ref{p:design} and Remark~\ref{r:irreducible}, E-Companion~\ref{s:pfdesign}).

\section{Two remedies: verification depth versus flags}\label{s:remedies}

A sponsor can bring $k$ below zero in two ways: by deepening verification or by flagging implausibly low reports. The low-report flag of specification \eqref{e:D} fires on unreported problems only, which no real flag can do. This section asks what a flag computed from reported rates costs, first against a fixed baseline rate and then against the rates of peer sites, and how depth should be allocated when sites differ in how well the flag sees them.

\subsection{A flag on reported rates}\label{s:flag}

In specification \eqref{e:D} the low-report flag fires on unreported problems only. A flag computed from reported rates cannot see why reports are low: a site that reports few adverse events because it leaves them unreported looks like a site that has fewer of them because it exerts effort. Suppose instead that the flag fires with probability $\psi[1-u(e)(1-g)]$, which falls in the reported problem rate $u(1-g)$ and is zero at the baseline rate. SDV and the KRI are as before, so
\begin{equation}\label{e:dflag}
d(e,g)=u\big[m+n(1-g)+\sigma g\big]+\psi\big[1-u(1-g)\big],
\end{equation}
which lies in $[0,1]$ under the standing assumption $m+\max\{n,\psi+\sigma\}\le 1$ because it is affine in $u$ and in $g$ and satisfies the bound at the corners of $[0,1]^2$ in $(u,g)$.

\begin{proposition}[A flag on reported rates]\label{p:flag}
Under \eqref{e:dflag}, let $a_\psi=m+n-\psi$.
\begin{enumerate}[(a)]
\item For every $e$, $d(e,\cdot)$ is linear with slope $-uk$, where $k=n-\psi-\sigma$ as before, so Theorem~\ref{t:sign} holds with the same $k$.
\item If $k\le 0$, then $g^*=0$, $e^*(\lambda)=\min\{1,\lambda\theta\max\{a_\psi,0\}/c_e\}$, and total harm $H(\lambda)$, with $\pi$ responding to behavior, is nonincreasing in $\lambda$.
\item $a_\psi=k+v_Ls(1+\eta)$. Hence, if $k\le 0$, the effort incentive satisfies $a_\psi\le v_Ls(1+\eta)$; if $k\le -v_Ls(1+\eta)$, escalation induces no effort and $H$ does not depend on $\lambda$; and among designs with the same $k$ and $v_L$, $a_\psi$ is strictly increasing in SDV depth $s$.
\item A site that does not under-report is flagged with probability $\psi\theta e$, which increases with its effort when $\psi>0$.
\end{enumerate}
\end{proposition}

The proof is in E-Companion~\ref{s:pfflag}. Part (a) shows that the threshold does not depend on how the flag is computed; part (c) shows what the flag costs. With a flag on reported rates, the KRI contributes to the effort incentive only through the same net relief $k$ that drives under-reporting: every unit by which the flag lowers $k$ also lowers the effort incentive $a_\psi$ by one unit, whereas every unit by which SDV depth lowers $k$ raises $a_\psi$ by $\eta$. The bound in (c) is not caused by the flag alone: a design that reaches $k\le 0$ through SDV without any flag has $m+n\le v_Ls(1+\eta)$ as well. The comparison is per unit of escalation strength (when $a_\psi>0$, effort still reaches its bound under strong enough escalation), and it ignores what each instrument costs. In the example of Figure~\ref{fig:example}, the flag that brings $k$ from $0.36$ to $-0.04$ leaves $a_\psi=0.04$, against $m+n=0.44$ when the flag sees only under-reporting; for $\lambda\le 0.16$ the same escalation strength induces one-eleventh of the effort, and total harm falls by 4\% at $\lambda=0.16$ and by 15\% at $\lambda=0.6$, against 55\%. A flag also escalates honest sites, with a probability that rises with their effort (part (d)); Remark~\ref{r:caplimit} returns to this.

\subsection{A flag relative to peers}\label{s:peer}

Central monitoring compares a site's reported rate with those of other sites \citep{venet2012,deviron2023}. Let a continuum of identical sites take the peer reported rate $r_p\in(0,1]$ as given, and let the flag fire only on reports below it, with probability $\psi[\phi_0+(1-r/r_p)^+]$, where $r=u(1-g)$ is the site's reported problem rate and $\phi_0\ge 0$ a base rate. In a symmetric equilibrium every site reports $r=r_p$. Writing $\nu=n-\sigma$, the trigger becomes
\begin{equation}\label{e:dpeer}
d=u(m+\sigma)+\nu\,r+\psi(1-r/r_p)^++\psi\phi_0,
\end{equation}
and the role of $k$ and $a_\psi$ is taken by $k_{r_p}=n-\sigma-\psi/r_p$ and $a_{r_p}=m+n-\psi/r_p$. We assume $m+\max\{n,\sigma\}+\psi(1+\phi_0)\le 1$.

\begin{proposition}[A peer-relative flag]\label{p:peer}
Under \eqref{e:dpeer}, let $\lambda>0$ and $\bar r_p=1-\lambda\theta^2(m+\sigma)/c_e$.
\begin{enumerate}[(a)]
\item At a site that reports like its peers ($u=r_p$, $g=0$), the right derivative of $d$ in $g$ is $-u\,k_{r_p}$, and the derivative of $d$ in effort, toward more effort than peers, is $-\theta a_{r_p}$ with $a_{r_p}=k_{r_p}+v_Ls(1+\eta)$.
\item If $v_Ls\ge wq_0$ ($\nu\le 0$), every best response to every $r_p$ has $g=0$, so every symmetric equilibrium is honest.
\item Let $\nu>0$. Effort $e$ with $g=0$ and $r_p=1-\theta e$ is a symmetric equilibrium if and only if $k_{r_p}\le 0$, $\lambda\theta a_{r_p}\le c_ee$ (unless $e=1$) and $c_ee\le\lambda\theta(m+\sigma)$ (unless $e=0$). In every such equilibrium with $e>0$, $c_ee\le\lambda\theta v_Ls(1+\eta)$.
\item Let $\nu>0$, $\lambda\theta(m+\sigma)<c_e$ and $k_{\bar r_p}<0$. There is $\varepsilon>0$ such that for every $r_p\in(\bar r_p-\varepsilon,\bar r_p)$ a symmetric equilibrium with peer reported rate $r_p$ and $g^*>0$ exists.
\item In every symmetric equilibrium the flag fires with probability $\psi\phi_0$.
\end{enumerate}
\end{proposition}

The proof is in E-Companion~\ref{s:pfpeer}. Parts (a) and (c) show that the contrast of Proposition~\ref{p:flag} survives: below the benchmark the flag deters at rate $\psi/r_p\ge\psi$, and each unit by which it lowers $k_{r_p}$ lowers the effort incentive by one unit, while above the benchmark it is silent, so in an honest equilibrium the indicator adds no effort incentive beyond what SDV supplies. What does not survive is the sufficiency of $k\le 0$. A one-sided peer flag pins a site's report to its peers' rather than to the truth, and part (d) shows that a common level of under-reporting can then be self-sustaining; its hypotheses hold for all weak enough escalation whenever $k<0<\nu$, so a design that is safe under a fixed-baseline flag admits under-reporting equilibria under a peer flag. Coverage that offsets the KRI relief on its own, $v_Ls\ge wq_0$, still rules out under-reporting in every equilibrium (part (b)). Part (e) adds that the flag cannot reveal which equilibrium is played: its firing rate is the same whether sites report honestly or all under-report alike. The under-reporting equilibria of part (d) are local, and they are mainly a feature of a sharp flag: when the flag is computed from Poisson-like counts and fires smoothly below the peer rate, only 8 of 257 random parameter sets with an honest equilibrium also had one with under-reporting, against our preregistered prediction of at least 10\% (E-Companion~\ref{s:pfpeer}). The same computation shows that the flag's marginal sensitivity at the peer rate grows with a site's patient volume, as the seeding estimates of Section~\ref{s:managerial} found.

\subsection{Sites that differ in flag sensitivity}\label{s:hetero}

Suppose then that sites $i=1,\dots,N$ differ only in the flag sensitivity $\psi_{0i}$, larger at larger sites, and that the sponsor chooses depth $s_i$ and escalated visit rate $v_{Hi}$ site by site under specification \eqref{e:D}, subject to a total budget $\sum_i\mathrm{Cost}(s_i,v_{Hi})\le K$ with $\mathrm{Cost}$ as in Proposition~\ref{p:depthfirst}. The worst case over $c_g\in\Gamma$ is taken site by site and all sites carry equal harm weight. The depth at which $k_i=0$, $s_{0i}=w(q_0-\psi_{0i})/v_L$, is largest where the flag is weakest.

\begin{proposition}[Escalate first where the flag works]\label{p:hetero}
Under \eqref{e:D}, let $w>0$, $\inf\Gamma=0$ and $N\,\mathrm{Cost}(s_{\min},v_L)\le K$, let the remaining hypotheses of Proposition~\ref{p:depthfirst} hold at every site, and let \eqref{e:detect} hold at $\min\{s_{0i},s_{\max}\}$ at every site with $s_{0i}>s_{\min}$.
\begin{enumerate}[(a)]
\item In every robust optimum, every site with $v_{Hi}>v_L$ has $k_i(s_i)\le 0$.
\item At a site with $v_{Hi}=v_L$ or $k_i(s_i)\le 0$, worst-case harm does not depend on $\psi_{0i}$.
\item Let $N=2$ and $\psi_{01}<\psi_{02}$. If some robust optimum escalates exactly one site, then some robust optimum escalates exactly site 2.
\end{enumerate}
\end{proposition}

The proof is in E-Companion~\ref{s:pfpeer}. A sponsor cannot make every site safe for escalation at once if the budget is tight, and the proposition says which sites come first: those whose flag already carries part of condition \eqref{e:safe}, because they reach $k_i\le 0$ at less depth. Part (c) is a weak statement, since escalating the large site can be strictly better; in a preregistered numerical check of two-site designs, whenever the budget allowed only one site to be covered and escalated, the robust optimum escalated the site with the more sensitive flag in all 30 cases (E-Companion~\ref{s:pfpeer}). The common intuition that small sites, whose reports are hardest to interpret, should be watched most closely thus applies to verification, not to indicator-triggered escalation: at small sites, where the seeding estimates put flag sensitivity near zero, escalation on a reported-event indicator should wait until depth reaches $s_{0i}$, which is highest there.

\begin{remark}[Escalation capacity]\label{r:caplimit}
The model places no limit on how many sites can be escalated. Under \eqref{e:dflag} at $g=0$ the trigger is $u(m+n)+\psi\theta e$, and its second term, a share $\psi\theta e/d$ of escalations, is owed to the flag firing at sites that report honestly. If at most a share $\bar\pi$ of sites can be escalated, so that triggered sites must be rationed whenever the triggers alone would escalate more, these escalations take capacity from sites with residual problems. In random parameter draws, adding a reported-rate flag that moves $k$ from positive to nonpositive raised the equilibrium escalation probability before rationing in 2,684 of 2,687 cases (E-Companion~\ref{s:pfpeer}); where capacity binds, the flag's cost therefore includes escalations diverted from sites that need them. Depth carries no such cost.
\end{remark}

\section{Calibrated model}\label{s:calib}

\subsection{Dynamic model and calibration}

The numerical model relaxes the reduced form. Each site faces a discounted two-state Markov decision problem with discount factor $0.9$. In each state it chooses effort and under-reporting on a $101\times 101$ grid of $[0,1]^2$; it bears the effort and under-reporting costs and a visit burden $b\,v(1+\gamma_bs)$ per period, with $v=v_L$ or $v_H$ depending on its state. SDV finds a problem during a visit with probability $\min\{1,s\,u\,(\eta+g)\}$, and the KRI fires with probability $w\min\{1,u[q_0(1-g)+\psi_0g]\}$. A normal site is escalated if either fires; an escalated site returns with probability $r$ (the counterpart of $\rho$) when neither fires. Escalated-state behavior, the escalated share and harm are all endogenous. Harm is $p_0u+h_rp_0g$ per site, scaled by $1-vs$, with $h_r$ the counterpart of $h$; spending is $[(1-\pi)v_L+\pi v_H](1+\gamma s)$ per site, where $\gamma$ is the cost of SDV depth relative to a visit, subject to a budget.

We fix $p_0=0.056$, the pre-SDV error rate in \citet{vandenbor2016}, and draw the remaining parameters from wide uniform priors (E-Companion~\ref{s:calibdetail}). We accept a parameter vector if it matches three moments at the status-quo design ($v_L=0.2$, $v_H=0.6$, $w=0.5$, $s=0.2$):
\begin{enumerate}[(i)]
\item the escalated share lies within $0.204\pm 0.04$, the share of FDA clinical-investigator inspections classified VAI or OAI in fiscal years 2020--2024 \citep{fdabimo2025};
\item the ratio of residual harm under 20\% SDV to residual harm under full SDV lies in $[1.5,2.5]$, bracketing the ratio $0.53\%/0.27\%=1.96$ reported by \citet{andersen2015};
\item halving routine visits raises residual harm by at most 10\%, consistent with the non-inferiority of risk-adapted monitoring \citep{brosteanu2017}.
\end{enumerate}
Of 5,163 draws, the first 600 accepted vectors form the calibrated set. Acceptance was computed on an $11\times 11$ grid, which cannot represent small amounts of under-reporting, so every reported experiment was re-solved on the $101\times 101$ grid with the same 600 vectors. The planner comparison uses the first 200 of them, as preregistered. On the fine grid, 529 of the 600 still meet all three moments, and restricting the results to these 529 changes them little. Preregistrations, the run history and the fine-grid restriction are reported in E-Companion~\ref{s:calibdetail}.

\subsection{Results}

Backfire frequencies depend on how detection of under-reporting is specified. Our main specification lets detection scale with the residual problem share, as in the reduced form, and includes a low-report flag. We adopted it after seeing the runs of an earlier specification with non-scaling detection and no flag, in which SDV detects under-reporting at a rate that does not scale with residual problems; status-quo backfire was 30--40\% of calibrated vectors there, against 3.7--5.5\% under the main specification (E-Companion~\ref{s:robust}; E-Companion~\ref{s:record} collects all such disclosures). We use scaling detection because non-scaling detection lets a site with no residual problems be caught under-reporting, but the frequencies below should be read with this choice in mind.

Table~\ref{tab:backfire} reports the share of calibrated parameter vectors in which halving escalation capacity ($v_H$ from 0.6 to 0.3) lowers long-run harm---that is, in which escalation backfires---and the median value of escalation capacity. Here backfire is measured by halving $v_H$, which also lowers the escalation burden and raises escalated-state harm $B$; it is therefore the design-level counterpart of $\mathrm{d}H/\mathrm{d}\lambda>0$, not the same object. We classify cells by $k_L=w(q_0-\psi_0)-v_Ls$, the value of $k$ at the normal-state design. Among the 2,300 design--parameter cells with positive KRI weight and $k_L\le 0$, escalation backfired in none, nor in the cells where the indicator carries no weight (4,100 cells with $k_L\le 0$ in all); normal-state under-reporting was zero except in 12 cells, all with $k_L\in(-0.01,0]$ and a positive exact marginal incentive (see below). Among the 1,300 cells with $k_L>0$, the site under-reported in 96.4\% and escalation backfired in 18.2\%. Across the three depths, backfire was strictly decreasing in SDV depth at each positive KRI weight, and the median value of escalation was strictly increasing in depth at every KRI weight.

\begin{table}[t]
\centering
\caption{Escalation backfire and the value of escalation capacity in the calibrated model (600 parameter vectors). Backfire: share of vectors in which halving $v_H$ lowers long-run harm. Value: median of (harm at $v_H=0.3$ minus harm at $v_H=0.6$)$/p_0$.}\label{tab:backfire}
\begin{tabular}{lccccccc}
\toprule
 & \multicolumn{3}{c}{Backfire share} & & \multicolumn{3}{c}{Median value of escalation} \\
\cmidrule{2-4}\cmidrule{6-8}
SDV depth $s$ & $w=0$ & $w=0.5$ & $w=1$ & & $w=0$ & $w=0.5$ & $w=1$ \\
\midrule
0.05 & 0.000 & 0.127 & 0.145 & & 0.0069 & 0.0328 & 0.0526 \\
0.20 & 0.000 & 0.037 & 0.055 & & 0.0250 & 0.0671 & 0.0908 \\
0.50 & 0.000 & 0.015 & 0.017 & & 0.0910 & 0.1427 & 0.1715 \\
\bottomrule
\end{tabular}
\end{table}

At the status-quo design ($s=0.2$, $w=0.5$), 30.7\% of calibrated vectors have $k_L>0$; with full KRI weight ($w=1$), a heavier-indicator counterfactual, the share is 44.3\%. These shares are selected jointly by the three moments and lean conservative: in a larger run of 30,000 draws from the same prior, whose first 600 accepted vectors are the calibrated set, the share is 34\% among all accepted draws, and dropping the escalation-share moment (i), the least credible, raises it to 55\% (E-Companion~\ref{s:calibdetail}). Under-reporting is present in most vectors with $k_L>0$ (91\% and 98\%), but outright backfire remains the minority outcome (3.7\% and 5.5\% of all vectors, against 30--40\% under non-scaling detection; coarse grid). The qualitative pattern is robust to the detection technology, but its magnitude is not. None of the three moments involves under-reporting, so they constrain $c_g$, $h_r$ and $\psi_0$ only weakly, and frequencies that depend on these parameters largely reflect their priors. A fourth moment shows that the frequency is fragile in the direction of more backfire. Read as the share of normal-state escalations that come with detected under-reporting, the 6.6\% of FDA inspections citing unreported adverse events (Section~\ref{s:msha}) is matched, within $[0.03,0.12]$, by only 8 of the 600 vectors; all have $k_L>0$ and cheap under-reporting, and escalation backfires at the status quo in 6 of them, while no cell with $k_L\le 0$ backfires (E-Companion~\ref{s:moment4}, where two of five preregistered predictions are reported as failed). We therefore emphasize the threshold rather than the frequency of backfire.

\subsection{Why the threshold carries over to the dynamic model}

The threshold extends to the dynamic model because its proof uses only the structure of the site's one-period problem. By the Bellman equation, a normal-state site solves problem \eqref{e:site} with escalation strength $0.9(V_H-V_L)$, where $V_L$ and $V_H$ are its continuation costs in the two states, and with its per-period escalation probability $P$ in place of $d$. Proposition~\ref{p:dynamic} (E-Companion~\ref{s:dynthr}) shows that escalation is costly to the site, $V_H>V_L$, and that the sign result of Theorem~\ref{t:sign} carries over with $P$ in place of $d$; in our specification the marginal incentive to under-report equals $u\,k_L$, with $k_L=w(q_0-\psi_0)-v_Ls$, up to a term proportional to the product of two per-period probabilities. In the fine-grid run, every one of the 2,244 cells with $w>0$ and a nonpositive exact marginal incentive had zero under-reporting and no backfire. The harm results do not extend in the same way, because $V_H-V_L$ moves with the design, so we establish them in the reduced form and verify their dynamic counterparts numerically.

\begin{figure}[t]
\centering
\includegraphics[width=0.68\textwidth]{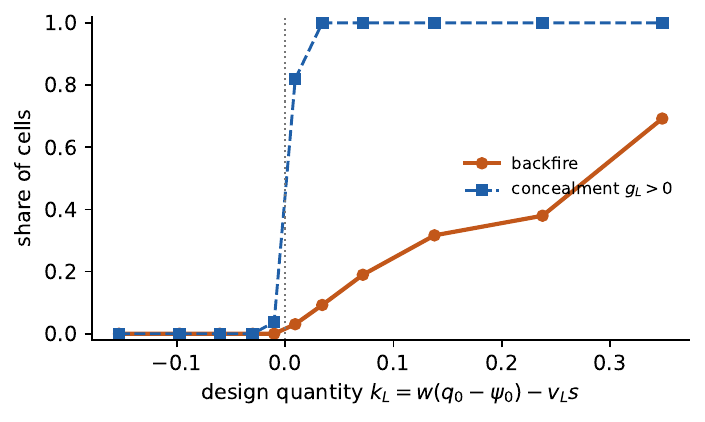}
\caption{Share of design--parameter cells with normal-state under-reporting and with escalation backfire, grouped by the design quantity $k_L$ (calibrated model; 3,600 cells with $w>0$; points at the median $k_L$ of each group). The dotted line marks $k_L=0$.}\label{fig:kL}
\end{figure}

Figure~\ref{fig:kL} shows how sharply the analytic threshold carries over to the dynamic model. When all cells with positive KRI weight are pooled and grouped by the design quantity $k_L$, backfire is absent in every cell with $k_L\le 0$, and under-reporting in all but 12 cells just below zero. Under-reporting appears as soon as $k_L$ turns positive, in 82\% of cells with $k_L\in(0,0.02]$ and in every cell beyond; backfire rises more slowly, to about one-third of cells for $k_L$ between 0.1 and 0.3, and higher beyond. The gap between the two curves is the region in which under-reporting is present but the effort response to escalation still dominates. For a sponsor, $k_L$ thus acts as a screening statistic: a design with $k_L\le 0$ removes the risk that under-reporting makes escalation backfire, although effort responses still matter for valuing escalation there (Proposition~\ref{p:paradox} and the planner comparison below), while a design with $k_L$ well above zero also needs an analysis of whether escalation backfires.

\subsection{The cost of mechanical evaluation}

We compare two planners who choose $(v_L,v_H,w,s)$ under the same budget. The optimal planner anticipates site responses. The mechanical planner observes behavior at the status quo and chooses the design that minimizes harm with behavior held fixed; sites then re-equilibrate. On the first 200 calibrated vectors (fine grid), the mechanical planner chose lower escalation capacity than the optimal planner in 78.5\% of cases (median $v_H$ of 0.60 versus 1.00) and left a median of 22\% more harm (10th--90th percentile 2\%--126\%). The median excess is 18\% among parameter sets whose optimal design has $k_L\le 0$ and 32\% among those whose optimal design has $k_L>0$, so the loss is substantial even where the optimal design leaves no under-reporting incentive. Two features bound the comparison, in opposite directions: the optimal planner knows $c_g$, unlike the worst-case sponsor of Proposition~\ref{p:depthfirst}, and its median $v_H$ lies at the top of the design grid; extending the grid raises the median excess to 31\% (E-Companion~\ref{s:calibdetail}; E-Companion~\ref{s:extra} gives further details). We therefore read the 22\% as an order of magnitude rather than a precise estimate. The decision-level loss mirrors Proposition~\ref{p:paradox}: a planner who sees only mechanical effects dismantles the escalation capacity whose value lies in the behavior it deters.

\begin{figure}[t]
\centering
\includegraphics[width=0.68\textwidth]{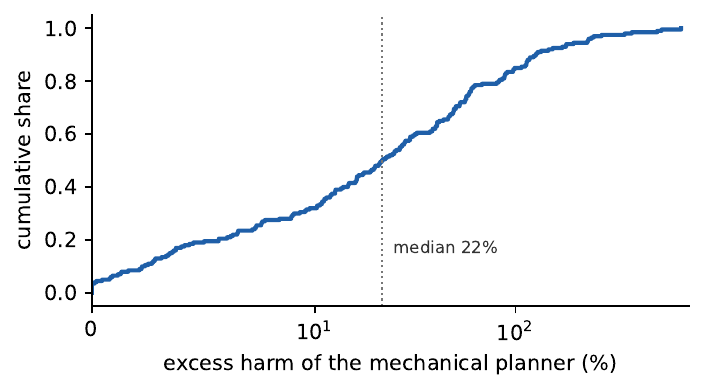}
\caption{Cumulative distribution of the excess harm of the mechanical planner over the optimal planner (200 calibrated vectors; horizontal axis linear below 10\% and logarithmic above). The dotted line marks the median.}\label{fig:loss}
\end{figure}

Figure~\ref{fig:loss} shows the whole distribution of the loss. It is wide: in 8.5\% of vectors the mechanical planner is within 2\% of the optimum, while in 15\% its design leaves more than twice the optimal harm. The size of the loss is therefore hard to predict without a behavioral model, but its direction is systematic: the mechanical planner underinvests in escalation capacity.

\section{Motivating institutional evidence}\label{s:msha}

Site-level data on clinical-trial KRIs, escalations and audit findings are held by sponsors and are not public, and field evidence that indicator triggers induce under-reporting is thin: central monitoring finds sites with implausibly low AE rates, but their reports usually improve after contact \citep{deviron2023}, and in workplace safety there is little evidence of manipulation around inspection cutoffs \citep{li2019}. The two analyses of public regulatory data below motivate the model. Neither tests its mechanism, because neither observes a monitoring design or the quantity $k$.

\textit{Adverse-event under-reporting in FDA inspections.} Among FDA investigator inspections with at least one citation of investigator obligations in fiscal years 2009--2025, 6.6\% (155 of 2,332) included a citation for failing to report adverse events to the sponsor. The share was higher after risk-based monitoring was endorsed internationally \citep{ich2016} than before (7.8\% against 5.0\%), but the rise came after 2020, when inspection selection also changed. The margin the model is about is thus a recurring inspection finding; the data do not show that escalation triggers caused it (E-Companion~\ref{s:fda}).

\textit{A report-triggered regime: U.S.\ mines.} From 2007 to 2013, the Mine Safety and Health Administration (MSHA) screened mines for a potential pattern of violations, a regime of escalated enforcement in which one screening route used an injury-severity measure computed from operator-reported lost workdays \citep{msha2011}. Mines that met the citation criteria thus gained trigger relief from lower reported severity. In a mine-year test on public MSHA files \citep{mshadata}, the share of operator-employee injuries recorded with no days away and no restriction did not rise after mines met the citation criteria: the estimate was $0.005$ (standard error 0.028), which excludes increases of more than about 5 percentage points but not smaller ones (Table~\ref{tab:msha}, E-Companion~\ref{s:mshadetail}). The model is consistent with this null, either because under-reporting is small when its cost $c_g$ is high or because injury reports could themselves be cited and audited, making the effective $k$ nonpositive; the test also probes the downgrading of reported severity rather than the outright non-reporting of most concern in trials. The null cautions against presuming that report-triggered escalation routinely breeds large-scale under-reporting, which is why we present $k\le 0$ as a design safeguard rather than a prediction of failure.

\section{Managerial implications}\label{s:managerial}

\subsection{A sequencing principle}

These results suggest three practices. First, sequence consequences after coverage: attach consequences to KRI signals, such as corrective-action plans, enrollment holds or the threat of closure, only once verification depth covers the net relief, that is, once $w(q_0-\psi_0)\le v_Ls$. The principle rests on the threshold, the safe region, the cost of reported-rate flags and the bias of mechanical evaluation (Theorems~\ref{t:sign} and \ref{t:safe}; Propositions~\ref{p:flag}, \ref{p:peer} and \ref{p:paradox}). Against a site that can under-report at no cost, Proposition~\ref{p:depthfirst} proves the corresponding statement for escalation itself, that is, for the extra visits escalated sites receive, under a condition on how harmful concealment is relative to what those visits detect. For consequences attached to escalation, the corresponding worst-case result needs escalated visits that impose no burden on the site (E-Companion~\ref{s:pfdesign}). Second, include indicators of implausibly low reporting in KRI sets, as some central monitoring tools already do \citep{venet2012}; such a flag substitutes for SDV coverage in condition \eqref{e:safe}, but not in the incentive for effort: if it is computed from reported rates against a fixed baseline, it weakens that incentive one for one (Proposition~\ref{p:flag}), so it can supplement verification but not replace it, and against a peer benchmark it no longer guarantees honest reporting (Proposition~\ref{p:peer}). Where sites differ in how well the flag sees them, KRI-triggered escalation is robustly worthwhile first at sites where it works, typically large ones, and at small sites it should wait for verification depth (Proposition~\ref{p:hetero}). Third, evaluate monitoring changes by their behavioral effects. In the safe region, when effort is interior, comparisons that count what monitoring finds understate the value of escalation capacity, the more so the better escalation deters (Proposition~\ref{p:paradox}).

\textit{Lax recording and deliberate concealment.} The model treats an event left out of the record the same way whether it was withheld on purpose or missed because recording is lax, and the threshold $k$ does not depend on which it is. The remedies that act on the cost of under-reporting do depend on it. Where under-reporting reflects lax recording, training, recording prompts in the case report form and support for site staff make complete recording cheaper relative to omission, which raises $c_g$ in the model; where it reflects concealment, sanctions for detected under-reporting do the same work, and Remark~\ref{r:sanction} shows that a direct sanction $\Phi$ shifts the threshold to $\lambda k>\Phi\sigma$. A higher $c_g$ lowers the amount of under-reporting when $k>0$ but does not remove it (Theorem~\ref{t:sign}), and a sanction removes it only at escalation strengths with $\lambda k\le\Phi\sigma$; only the design levers in $k$ remove it at every escalation strength. A sponsor that cannot tell the two causes apart can therefore rely on depth, which works against both.

\subsection{Checking the condition}

The quantities in condition \eqref{e:safe} can be estimated from data a sponsor already holds. SDV coverage $v_Ls$ is set by the monitoring plan: with one routine visit in five periods and 20\% SDV, $v_Ls=0.04$. The sensitivity $q_0$ of a reported-event KRI is a slope: the change in the firing probability per unit change in the reported problem share. The share of sites with SDV-confirmed problems at which the indicator fired measures a firing level, $uq_0$ in the model, rather than this slope; the seeding procedure below perturbs reports and estimates the relevant slope, net of detection, directly. The sensitivity $\psi_0$ of a low-report flag can be estimated from validation studies of central statistical monitoring, which seed or reconstruct under-reporting and record how often it is flagged \citep{venet2012,deviron2023}. To gauge its size, we applied the seeding procedure below to the comparator arms of four multicenter oncology trials shared through Project Data Sphere \citep{pdsdata}, with 89 to 151 sites each and a peer-relative low-AE flag set to fire at 5\% of sites. Deleting 5\% of one site's reported adverse events raised its flag probability by 0.08 to 0.34 per unit of under-reported share among sites with at least three patients, the same order as the range $[0,0.3]$ we assume for $\psi_0$ in the calibration; at sites with three to nine patients, 72\% of those with at least three, the estimate at a 20\% deletion was below 0.05 in three of the four trials (E-Companion~\ref{s:pds}). A low-report flag can thus carry part of condition \eqref{e:safe} at large sites, while at small sites the condition rests on SDV coverage. Suppose that half of the signals of a reported-AE indicator lead to escalation ($w=0.5$) and its sensitivity is $q_0=0.3$. Then $wq_0=0.15$, which exceeds $v_Ls=0.04$, so the design lies in the under-reporting region unless the indicator flags under-reporting with $\psi_0\ge 0.22$, SDV coverage is raised almost fourfold, or the weight is cut to $w\le 0.13$. None of these is free. A flag on reported rates also weakens the effort incentive (Proposition~\ref{p:flag}); added coverage costs monitoring time; and a lower weight routes fewer problem sites to escalated visits, which raises harm when no deterrent is attached (E-Companion~\ref{s:pfdesign}, after Corollary~\ref{c:wdesign}). The condition says which design is safe, not which is cheapest; Proposition~\ref{p:depthfirst} and E-Companion~\ref{s:pfdesign} compare designs under a budget. When several indicators are used, Remark~\ref{r:multi} gives the aggregate $k$.

\subsection{A seeding procedure for the under-reporting margin}

When detection is nonlinear in the amount under-reported, the relevant quantity is the marginal one, $k_0=-D'(0)$, and the linear $k$ can misclassify a design (Section~\ref{s:sign}). Because $k_0$ is a derivative at zero under-reporting, it can be estimated on historical data without observing any actual under-reporting: delete a small share of one site's reported events from the indicator inputs, holding the other sites' reports fixed, recompute the trigger, including any low-report flag and SDV detection simulated from the monitoring plan, and take minus the change in the average firing probability per unit deleted (E-Companion~\ref{s:seed} gives the steps). A positive estimate places the design in the under-reporting region whatever its average detection rates. The test is one-sided: it can detect the under-reporting margin but cannot certify its absence, because the trigger may fall with under-reporting at amounts larger than those tried.

\subsection{Beyond clinical trials}

The condition $k\le 0$ uses nothing specific to clinical trials. It requires an overseer that escalates scrutiny partly on self-reported indicators, a unit that can under-report some of what those indicators measure, and a routine verification process that can uncover the under-reporting. Table~\ref{tab:settings} maps the three components of $k$ onto other settings in which such oversight is common. In each, the sequencing principle that the results suggest has the same content: before attaching consequences to a self-reported indicator, the overseer should check that routine verification, or a flag for implausibly good reports, offsets the relief that under-reporting buys.

\begin{table}[t]
\centering
\caption{The components of the design quantity $k=w(q_0-\psi_0)-v_Ls$ in other oversight settings (illustrative).}\label{tab:settings}
\small
\begin{tabular}{>{\raggedright\arraybackslash}p{0.17\textwidth}>{\raggedright\arraybackslash}p{0.24\textwidth}>{\raggedright\arraybackslash}p{0.24\textwidth}>{\raggedright\arraybackslash}p{0.24\textwidth}}
\toprule
Setting & Self-reported indicator ($wq_0$) & Flag for implausible reports ($w\psi_0$) & Routine verification ($v_Ls$) \\
\midrule
Clinical trials & adverse-event and deviation rates reported by sites & low adverse-event rate relative to other sites & on-site source data verification \\
Supplier audits & supplier-reported compliance and incident data & reports that are better than peers or than past audits & announced or unannounced factory audits \\
Nursing-home quality & self-reported staffing and injury measures & measures inconsistent with claims or inspection data & standard health inspections \\
Workplace safety & employer-reported injury and illness records & injury rates far below industry levels & records audits and inspections \\
\bottomrule
\end{tabular}
\end{table}

The evidence from these settings is consistent with the model, although the settings are not directly comparable. Inflation of self-reported nursing-home measures \citep{han2018} and under-reporting of major falls \citep{sanghavi2020} arose in self-reported measures that carried weight in public ratings and were not directly verified by inspections, whereas the mine-safety benchmark of Section~\ref{s:msha}, in which reporting was subject to separate citations and audits, showed no detectable response.

\subsection{Limits of the principle}

The principle has three limits. First, $k\le 0$ is sufficient, not necessary, for escalation to be harmless, and the principle concerns safety guarantees, not a prediction that escalation backfires. At the status-quo design of the calibrated model, 30.7\% of parameter sets have $k_L>0$ (44.3\% with full KRI weight), yet escalation backfires in only 3.7\% (5.5\%) of all parameter sets under the main detection specification, so in most calibrated designs with $k>0$ escalation still lowers harm, and deferring consequences there forgoes that gain. This frequency is fragile: the parameter sets that match the observed rate of adverse-event under-reporting backfire far more often (Section~\ref{s:calib}). The condition is a safeguard against under-reporting and the backfire it can cause. It does not remove the need for a behavioral model to value escalation: effort responses matter most precisely in the safe region (Proposition~\ref{p:paradox} and Section~\ref{s:calib}). Second, the condition concerns behavior in the normal state; in the escalated state, intensive verification usually makes under-reporting less attractive, although $k_H=w(q_0-\psi_0)-v_Hs$ can be positive at low depth, and the dynamic model allows for under-reporting there. Third, apart from the flag sensitivity of Proposition~\ref{p:hetero}, the model treats sites as homogeneous. With other heterogeneity, $k$ varies with site-level parameters such as $q_0$, and the condition can be applied site by site or to the most permissive site.

\section{Conclusion}\label{s:concl}

Risk-based monitoring replaces part of verification with indicators reported by the monitored party. Under a linear trigger, whether this substitution is safe is governed by one design quantity. When verification coverage and low-report flags outweigh the indicator's sensitivity to problems that can go unreported ($k\le 0$), escalation can be strengthened without inducing under-reporting or backfire through site behavior, and a sponsor who ignores effort responses undervalues it. When they do not ($k>0$), under-reporting is present at every escalation strength, and escalation can backfire. SDV depth is the lever that moves the design toward the safe region, and in the calibrated model it also raises the value of escalation. A flag can move the design there too, but at a cost in effort incentive, without a guarantee once it is measured against peers, and only where it sees the site. Together, these results suggest a sequencing principle: attach consequences to indicator signals only once verification covers the net relief that under-reporting buys. Against a site that can under-report at no cost, and when concealment is harmful enough relative to what escalated visits detect, this is a theorem for escalation itself (Proposition~\ref{p:depthfirst}); it is a worst-case guarantee, not a prediction of backfire.

The analysis has limitations. The exact results hold behavior in the escalated state and the exit rate fixed; the dynamic model relaxes this numerically but not analytically. The harm and value results assume a linear trigger; Theorem~\ref{t:sign} covers the sign of under-reporting for general detection, but the magnitude of backfire depends on the technology (3.7--5.5\% of calibrated parameter sets at the status quo under the main specification and 30--40\% under non-scaling detection; E-Companion~\ref{s:record}). The calibration uses three moments and is set-identified, so it delimits plausible regions rather than point estimates, and one of its moments equates sponsor escalation with regulatory inspection findings. Detected under-reporting is punished only through escalation; with direct sanctions the threshold depends on escalation strength (Remark~\ref{r:sanction}). Finally, the field evidence we could assemble shows that the under-reporting margin is real but does not show indicator-triggered under-reporting. Testing the model's prediction directly requires site-level data on KRI signals, monitoring intensity and audit outcomes, which sponsors and regulators hold but do not publish.

\section*{Declaration of generative AI use}
The authors used two generative AI tools: Claude Opus 5.5 (Anthropic), through the Claude Code application, and Gemini (model gemini-4-neon, Google), through the Antigravity command-line interface. They were used (i) to search and classify the literature, (ii) as coding assistants to write and debug the numerical code, (iii) to draft derivations and proofs, which the authors then reviewed, and to provide independent critical reviews of them, and (iv) to draft and copyedit the manuscript text. The reason for use was to speed up literature search, derivation, coding and checking, and to improve the English of the manuscript. No AI tool was used to generate or alter data or results: all numerical results come from the authors' code, whose procedures and predictions were preregistered before each run. The authors reviewed and revised all AI-assisted text and code, verified every reference against its DOI or official source, and take full responsibility for the content.

\section*{Data availability statement}
The mine-safety data are publicly available from MSHA \citep{mshadata}. The FDA inspection citations are from the FDA Data Dashboard citations dataset \citep{fdadashboard}, downloaded on 7 December 2026. The clinical-trial adverse-event data are available to registered users of Project Data Sphere \citep{pdsdata} (data sets 262, 263, 264 and 272, downloaded on 14 December 2026) and cannot be redistributed by the authors. The code for all numerical experiments, the preregistration documents and the analysis scripts are available to the review team through the editorial office and will be deposited in a public repository upon acceptance, in line with the journal's data and code disclosure policy.

\bibliographystyle{informs2014}
\bibliography{refs}

\clearpage
\appendix
\renewcommand{\thesection}{EC.\arabic{section}}
\setcounter{section}{0}
\begin{center}\Large\bfseries E-Companion\end{center}
\renewcommand{\theequation}{EC.\arabic{equation}}
\setcounter{equation}{0}
\makeatletter
\def\ECsetH#1{\@ifundefined{c@#1}{}{\expandafter\def\csname theH#1\endcsname{EC.\arabic{#1}}}}
\ECsetH{section}\ECsetH{equation}\ECsetH{theorem}\ECsetH{proposition}\ECsetH{lemma}\ECsetH{corollary}\ECsetH{remark}\ECsetH{definition}\ECsetH{assumption}\ECsetH{example}\ECsetH{table}\ECsetH{figure}
\def\theHsubsection{EC.\arabic{section}.\arabic{subsection}}
\makeatother

Throughout, the notation and standing assumptions are those of Section~\ref{s:model}: $c_e,c_g>0$, $\theta\in(0,1)$, $h,p_0,\eta,v_L>0$, $w,q_0,\psi_0\ge 0$ with $m+n>0$, $0<v_Ls<1$, $v_Hs\le 1$, $\rho\in(0,1]$, $\lambda\ge 0$ ($\lambda>0$ wherever a result says so, as in Theorems~\ref{t:sign} and \ref{t:safe}), and $e_H\in[0,1]$ fixed. Hence $u=1-\theta e\in(0,1]$ on $[0,1]$, $A_0=p_0(1-v_Ls)>0$ and $B\ge 0$. The objective \eqref{e:site} is continuous on the compact set $[0,1]^2$, so minimizers exist; they need not be unique, because the objective is not jointly convex when $\lambda\theta|k|>\sqrt{c_ec_g}$. All statements about $g^*$ apply to every minimizer.

\section{Proof of Theorem~\ref{t:sign}}\label{s:pf1}

Fix any $e\in[0,1]$, so $u>0$. The part of the objective that depends on $g$ is
\[
\phi(g)=\frac{c_g}{2}g^2+\lambda u\,D(g).
\]
(a) If $D$ is nondecreasing on $[0,1]$, then $\phi$ is the sum of a strictly increasing function and a nondecreasing one on $[0,1]$, so its unique minimizer is $g=0$. This holds for every $e$, hence at every joint minimizer.

(b) If $k_0=-D'(0)>0$, the right derivative of $\phi$ at $0$ is $\lambda uD'(0)=-\lambda uk_0<0$. So $g=0$ does not minimize $\phi$ for any $e$, and no joint minimizer has $g^*=0$. The case $g^*=1$ is included in $g^*>0$.

In the linear specification \eqref{e:D}, $D(g)=n-kg$, so $D'(g)=-k$ for all $g$: $D$ is nondecreasing iff $k\le 0$, and $k_0=k$. \hfill$\square$

\textit{Gap between (a) and (b).} If $D'(0)\ge 0$ but $D$ decreases somewhere on $(0,1]$, under-reporting may pay only at scale. In our numerical checks with concave detection and convex low-report flags (Section~\ref{s:checks}), this occurred in 1.3\% of draws.

\section{Proof of Theorem~\ref{t:safe}}\label{s:pf2}

We first derive the effect of effort and under-reporting on total harm for arbitrary $(e,g)$. Write $c(g)=m+n-kg=m+n(1-g)+(\psi+\sigma)g\ge 0$, so that $d=u\,c(g)$, and recall $A=A_0(u+hg)$, $\pi=d/(d+\rho)$ and $1-\pi=\rho/(d+\rho)$.

\begin{lemma}[Effort]\label{l:effort}
For any $(e,g)\in[0,1]^2$,
\[
\frac{\partial H}{\partial e}=-\frac{\rho\theta}{(d+\rho)^2}\Big[A_0\big(\rho-hg\,c(g)\big)+c(g)\,B\Big].
\]
At $g=0$ this is $-\rho\theta[A_0\rho+(m+n)B]/(d+\rho)^2<0$.
\end{lemma}

\proof{Proof.}
$\partial H/\partial e=(1-\pi)A_e+(B-A)\pi_e$ with $A_e=-A_0\theta$ and $\pi_e=\rho d_e/(d+\rho)^2=-\rho\theta c/(d+\rho)^2$. Hence
\[
\frac{\partial H}{\partial e}=-\frac{\rho\theta}{(d+\rho)^2}\big[A_0(d+\rho)+(B-A)c\big].
\]
Since $cA=A_0(uc+hgc)=A_0(d+hgc)$, the bracket equals $A_0(\rho-hgc)+cB$. At $g=0$ it equals $A_0\rho+(m+n)B>0$ because $A_0,\rho>0$ and $B\ge 0$.
\Halmos\endproof

\begin{lemma}[Under-reporting]\label{l:underrep}
For any $(e,g)\in[0,1]^2$,
\[
\frac{\partial H}{\partial g}=\frac{\rho}{(d+\rho)^2}\Big[(d+\rho)A_0h+(A-B)\,u\,k\Big].
\]
\end{lemma}

\proof{Proof.}
$\partial H/\partial g=(1-\pi)A_g+(B-A)\pi_g$ with $A_g=A_0h$ and $\pi_g=\rho d_g/(d+\rho)^2=-\rho uk/(d+\rho)^2$.
\Halmos\endproof

\textit{Proof of Theorem~\ref{t:safe}.} Let $k\le 0$. By Theorem~\ref{t:sign}, $g^*=0$ at every $\lambda>0$. The remaining problem in $e$ is $c_ee^2/2-\lambda\theta(m+n)e$ plus a constant, which is strictly convex with unique minimizer $e^*(\lambda)=\min\{1,\lambda\theta(m+n)/c_e\}$. This is continuous and nondecreasing in $\lambda$, and strictly increasing on $(0,c_e/(\theta(m+n)))$. Total harm along the equilibrium path is $H(\lambda)=\tilde H(e^*(\lambda))$, where $\tilde H(e)=H(e,0)$ is continuously differentiable with $\tilde H'(e)<0$ by Lemma~\ref{l:effort}. The composition is continuous and nonincreasing, strictly decreasing where $e^*$ is strictly increasing, and constant for $\lambda\ge c_e/(\theta(m+n))$; at that point only one-sided derivatives exist. With $\pi$ held fixed, $A=A_0u$ is strictly decreasing in $e$, so the same argument applies. \hfill$\square$

\section{Proofs for Section~\ref{s:backfire}}\label{s:pf3}

\textit{Proposition~\ref{p:underrep}} is Lemma~\ref{l:underrep}. If $k>0$ and $B\le A$, both terms in the bracket are nonnegative and the first is strictly positive. The expression for $\partial H/\partial e$ in the text is Lemma~\ref{l:effort}.

\textit{Proposition~\ref{p:value}.} Let $k>0$ and $a=m+n$. For $\lambda\theta k<\sqrt{c_ec_g}$ the objective is strictly convex, and for $\lambda$ small its unique minimizer is interior and solves
\[
c_ee=\lambda\theta\,c(g),\qquad c_gg=\lambda u k.
\]
By the implicit function theorem, $(e^*,g^*)\to(0,0)$ as $\lambda\to 0^+$, with $\mathrm{d}e^*/\mathrm{d}\lambda\to\theta a/c_e$ and $\mathrm{d}g^*/\mathrm{d}\lambda\to k/c_g$. Hence
\[
V^\pi(0^+)=-\Big(\frac{\partial H}{\partial e}\frac{\theta a}{c_e}+\frac{\partial H}{\partial g}\frac{k}{c_g}\Big)\Big|_{(0,0)}.
\]
At $(0,0)$, $u=1$, $d=a$, $c=a$ and $A=A_0$. Lemmas~\ref{l:effort} and \ref{l:underrep} give
\[
V^\pi(0^+)=\frac{\rho}{(a+\rho)^2}\left\{\frac{\theta^2a\,[A_0\rho+aB]}{c_e}-\frac{k\,[(a+\rho)A_0h+(A_0-B)k]}{c_g}\right\}.
\]
If the braces are negative, $H(\lambda)>H(0)$ for small $\lambda>0$; if they are zero, the sign is decided by higher-order terms. \hfill$\square$

\textit{Limit $\rho\to\infty$.} Letting $\rho\to\infty$ in $V^\pi(0^+)$ gives $A_0[\theta^2a/c_e-hk/c_g]$; dividing by $A_0$ gives the bracket in the text. Since $\rho\le 1$ in the discrete-time model, this limit is a formal benchmark corresponding to a continuous-time return rate.

\textit{Corollary~\ref{c:entry}.} With $\pi$ held at $\pi_0=a/(a+\rho)$, $-\mathrm{d}H/\mathrm{d}\lambda$ at $0^+$ equals $(1-\pi_0)[-A_e\theta a/c_e-A_gk/c_g]=(1-\pi_0)A_0[\theta^2a/c_e-hk/c_g]$, which is $\rho(a+\rho)A_0[\theta^2a/c_e-hk/c_g]/(a+\rho)^2$. Subtracting it from $V^\pi(0^+)$ in Proposition~\ref{p:value}, the terms in $A_0\rho$ and $A_0h$ cancel and
\[
V^\pi(0^+)-V_{\mathrm{fix}}(0^+)=\frac{\rho}{(a+\rho)^2}\left[\frac{\theta^2a^2(B-A_0)}{c_e}-\frac{(A_0-B)k^2}{c_g}\right]. \qquad\square
\]

\textit{Complementarity.} With $\mathcal{B}=\theta^2(m+n)/c_e-hk/c_g$, $\partial(m+n)/\partial s=v_L\eta$ and $\partial k/\partial s=-v_L$ (neither $n$ nor $\psi$ depends on $s$), so $\partial\mathcal{B}/\partial s=v_L[\theta^2\eta/c_e+h/c_g]>0$. Likewise $\partial(m+n)/\partial w=q_0$ and $\partial k/\partial w=q_0-\psi_0$, which gives $\partial\mathcal{B}/\partial w$ in E-Companion~\ref{s:extra}; it is negative iff $h(q_0-\psi_0)/c_g>q_0\theta^2/c_e$, which requires $q_0>\psi_0$. For the fixed-$\pi$ value $V_{\mathrm{fix}}=(1-\pi_0)p_0(1-v_Ls)\mathcal{B}$ with $\pi_0$ held constant, $\partial V_{\mathrm{fix}}/\partial s=(1-\pi_0)p_0[(1-v_Ls)\partial\mathcal{B}/\partial s-v_L\mathcal{B}]$, which is negative iff $v_L\mathcal{B}>(1-v_Ls)\partial\mathcal{B}/\partial s$. This requires $\mathcal{B}>0$ but no particular depth: with $h/c_g$ small, $\partial\mathcal{B}/\partial s\approx v_L\theta^2\eta/c_e$ while $\mathcal{B}\approx\theta^2(m+n)/c_e$, so the condition is roughly $m+n>(1-v_Ls)\eta$, that is, $wq_0>\eta(1-2v_Ls)$, which can hold at low depth when $wq_0$ is large relative to the relative detection rate $\eta$. For example, with $\theta=0.7$, $v_L=0.2$, $\eta=0.5$, $w=1$, $q_0=0.6$, $\psi_0=0$, $c_e=0.05$, $c_g=0.1$, $h=0.01$, $p_0=1$ and $\rho=0.5$ (so $k=0.59$ at $s=0.05$ and $k=0.56$ at $s=0.2$, and the standing assumptions hold), $\partial V_{\mathrm{fix}}/\partial s$ is $-0.083$ at $s=0.05$ and $-0.109$ at $s=0.2$ with $\pi_0$ fixed, and $-0.321$ and $-0.339$ when $\pi_0$ responds to $s$. The comparative static of $V_{\mathrm{fix}}$ also omits the dependence of $\lambda$ on $s$ through $\Delta$; we therefore state complementarity only for the bracket $\mathcal{B}$.

\section{Proof of Proposition~\ref{p:paradox}}\label{s:pf4}

Let $k\le 0$, so $g^*=0$, $a=m+n$ and $d=au$. With $e^*\in(0,1)$, $e^*=\beta\kappa(v_H-v_L)(1+\gamma_bs)\theta a/c_e$ and
\[
\frac{\partial e^*}{\partial v_H}=\frac{\beta\kappa(1+\gamma_bs)\theta a}{c_e}>0.
\]
With behavior frozen, $v_H$ does not affect $d$ or $\pi$; it enters only through $B$, so the mechanical effect is $\partial H/\partial v_H|_e=\pi\,\partial B/\partial v_H=-\pi p_0(1-\theta e_H)s<0$ (using $s>0$, $\theta e_H<1$). The behavioral effect adds $(\partial H/\partial e)(\partial e^*/\partial v_H)<0$ (Lemma~\ref{l:effort}). Using $\pi=d/(d+\rho)$,
\[
R_{v_H}-1=\frac{\rho\theta\,(\partial e^*/\partial v_H)\,[A_0\rho+aB]}{d(d+\rho)\,p_0(1-\theta e_H)s}>0.
\]
For the comparative statics in $\kappa$ (with $e^*<1$): $a$, $B$, $\rho$ and $e_H$ do not depend on $\kappa$; $e^*$ is strictly increasing in $\kappa$, so $d=a(1-\theta e^*)$ and $\pi=d/(d+\rho)$ are strictly decreasing, and $1/[d(d+\rho)]$ is strictly increasing; $\partial e^*/\partial v_H$ is strictly increasing in $\kappa$. All factors of $R_{v_H}-1$ are positive and weakly increasing in $\kappa$, one strictly, so $R_{v_H}$ is strictly increasing. The same argument applies to $\beta$ and to $1/c_e$. At the corner $e^*=1$, $\partial e^*/\partial v_H=0$ and $R_{v_H}=1$. \hfill$\square$

Two remarks. The ratio rises partly because the mechanical term, proportional to $\pi$, shrinks; the level of the behavioral term, $|\partial H/\partial e\cdot\partial e^*/\partial v_H|$, also rises in $\kappa$. And if the site weighed the expected duration of escalation, $\Delta/\rho$, instead of $\Delta$, this would only rescale $\kappa$.

\section{Proof of Proposition~\ref{p:flag}}\label{s:pfflag}

(a) Expanding \eqref{e:dflag},
\[
d(e,g)=u(m+n)+\psi(1-u)-u\,(n-\psi-\sigma)\,g=u(m+n)+\psi(1-u)-ukg .
\]
For fixed $e$, the part of the objective \eqref{e:site} that depends on $g$ is $c_gg^2/2-\lambda ukg$, as in the linear specification. The proof of Theorem~\ref{t:sign} therefore applies with $D'(g)=-k$.

(b) Let $k\le 0$. By (a), $g^*=0$. At $g=0$, $d=ua_\psi+\psi$ and $\partial d/\partial e=-\theta a_\psi$, so the problem in $e$ is $c_ee^2/2-\lambda\theta a_\psi e$ plus a constant. If $a_\psi\le 0$, its minimizer is $e^*=0$ for every $\lambda$, and $H$ does not depend on $\lambda$. If $a_\psi>0$, $e^*(\lambda)=\min\{1,\lambda\theta a_\psi/c_e\}$, which is continuous and nondecreasing. At $g=0$, $A=A_0u$ and $\pi=d/(d+\rho)$, so
\[
\frac{\partial H}{\partial e}=(1-\pi)A_e+(B-A)\pi_e
=-\frac{\rho\theta}{(d+\rho)^2}\Big[A_0(d+\rho)+(B-A_0u)a_\psi\Big]
=-\frac{\rho\theta}{(d+\rho)^2}\Big[A_0(\rho+\psi)+a_\psi B\Big],
\]
using $A_e=-A_0\theta$, $\pi_e=-\rho\theta a_\psi/(d+\rho)^2$ and $d-ua_\psi=\psi$. The bracket is positive because $A_0,\rho>0$ and $\psi,B,a_\psi\ge 0$. The composition argument in the proof of Theorem~\ref{t:safe} then gives that $H(\lambda)$ is continuous and nonincreasing.

(c) Since $n-\psi=k+\sigma$ and $m=\sigma\eta$ with $\sigma=v_Ls$, $a_\psi=k+v_Ls(1+\eta)$. The bound for $k\le 0$ is immediate. If $k\le -v_Ls(1+\eta)$, then $a_\psi\le 0$, and by (b) $e^*=0$ and $H$ is constant in $\lambda$. With $k$ and $v_L$ fixed, $\partial a_\psi/\partial s=v_L(1+\eta)>0$.

(d) At $g=0$ the flag fires with probability $\psi(1-u)=\psi\theta e$, strictly increasing in $e$ when $\psi>0$. \hfill$\square$

\section{Proofs and checks for Sections~\ref{s:peer} and \ref{s:hetero}}\label{s:pfpeer}

\textit{Setup for Proposition~\ref{p:peer}.} Write the site's problem in $(u,r)$ with $u=1-\theta e\in[1-\theta,1]$ and $r=u(1-g)\in[0,u]$. Its objective is
\[
C(u,r;r_p)=\frac{c_e(1-u)^2}{2\theta^2}+\frac{c_g}{2}\Big(1-\frac{r}{u}\Big)^2+\lambda\,d(u,r;r_p),
\]
with $d$ from \eqref{e:dpeer}, $\lambda>0$, $\psi\ge 0$, and $\nu=n-\sigma$. Note $m+\sigma=v_Ls(1+\eta)$ and $a_{r_p}=k_{r_p}+m+\sigma$.

\begin{lemma}\label{l:peer}
Fix $u$ and $r_p$. $C(u,\cdot;r_p)$ is strictly convex on $[0,u]$. (i) If $\nu\le 0$, its minimizer is $r^*=u$. (ii) If $\nu>0$ and $k_{r_p}\le 0$, then $r^*=u$ if $u\le r_p$, and $r^*=\max\{r_p,\tilde r\}$ with $\tilde r=u-\lambda u^2\nu/c_g$ if $u>r_p$.
\end{lemma}
\proof{Proof.} The first term in $r$ is a strictly convex quadratic, and $\nu r+\psi(1-r/r_p)^+$ is convex and piecewise linear with slope $\nu-\psi/r_p=k_{r_p}$ below $r_p$ and $\nu$ above it. Write $C_r$ for the one-sided derivatives in $r$; $C_r=-c_g(1-r/u)/u+\lambda\cdot$slope. (i) Both terms are nonpositive for $r<u$, so $r^*=u$. (ii) If $u\le r_p$, the slope is $k_{r_p}\le 0$ on $[0,u]$ and $r^*=u$. If $u>r_p$, then $C_r\le 0$ on $[0,r_p)$, and on $(r_p,u]$, $C_r=(c_g/u^2)(r-\tilde r)$ with $\tilde r<u$. If $\tilde r>r_p$, $C$ falls up to $\tilde r$ and rises after it; if $\tilde r\le r_p$, $C$ rises on $(r_p,u]$ and, being continuous at $r_p$ and nonincreasing on $[0,r_p]$, is minimized at $r_p$.
\Halmos\endproof

\textit{Proof of Proposition~\ref{p:peer}.} (a) In terms of $(u,g)$, $d=u[m+n(1-g)+\sigma g]+\psi[\phi_0+(1-u(1-g)/r_p)^+]$. At $u=r_p$ and $g=0^+$ the flag term is $\psi g$, so $\partial d/\partial g=-u(n-\sigma)+\psi=-u(n-\sigma-\psi/u)=-u\,k_{r_p}$. Along $g=0$ with $u<r_p$, $d=u(m+n)+\psi(\phi_0+1-u/r_p)$, so $\partial d/\partial u=m+n-\psi/r_p=a_{r_p}$ and $\partial d/\partial e=-\theta a_{r_p}$; and $a_{r_p}-k_{r_p}=m+\sigma=v_Ls(1+\eta)$.

(b) By Lemma~\ref{l:peer}(i), $r^*=u$, that is $g^*=0$, for every $u$ and $r_p$.

(c) Let $C(u)=\min_rC(u,r;r_p)$ and $e=(1-u)/\theta$. \emph{Necessity of $k_{r_p}\le 0$}: if $k_{r_p}>0$, the left derivative of $C(r_p,\cdot;r_p)$ at $r=r_p$ is $\lambda k_{r_p}>0$, so lowering $r$ lowers cost. Let $k_{r_p}\le 0$. \emph{Region $u\le r_p$}: by Lemma~\ref{l:peer}, $r^*=u$ and $C(u)=c_e(1-u)^2/(2\theta^2)+\lambda[u(m+n)+\psi(\phi_0+1-u/r_p)]$, a strictly convex quadratic whose derivative at $u=r_p$ is $L=-c_ee/\theta+\lambda a_{r_p}$. If $L\le 0$, $C$ is minimized over $u\le r_p$ at $u=r_p$; if $L>0$ and $e<1$, slightly more effort lowers cost; if $e=1$ there is no smaller $u$. \emph{Region $u\ge r_p$}: for every $r$, dropping the nonnegative under-reporting cost and minimizing the piecewise-linear term at $r=r_p$ (its minimizer when $k_{r_p}\le 0<\nu$) gives $C(u,r;r_p)\ge\hat C(u)=c_e(1-u)^2/(2\theta^2)+\lambda[u(m+\sigma)+\nu r_p+\psi\phi_0]$, with $\hat C(r_p)=C(r_p,r_p;r_p)$. $\hat C$ is strictly convex with derivative $R=-c_ee/\theta+\lambda(m+\sigma)$ at $u=r_p$. If $R\ge 0$, $C(u,r;r_p)\ge C(r_p,r_p;r_p)$ for $u\ge r_p$. If $R<0$ and $e>0$, then $C(r_p+t,r_p;r_p)-C(r_p,r_p;r_p)=tR+O(t^2)<0$ for small $t>0$; if $e=0$ there is no larger $u$. The three conditions are therefore necessary and sufficient, and the bound follows from $c_ee\le\lambda\theta(m+\sigma)=\lambda\theta v_Ls(1+\eta)$.

(d) At $r_p=\bar r_p$, $\bar e=(1-\bar r_p)/\theta=\lambda\theta(m+\sigma)/c_e\in(0,1)$, $R=0$ and $L=\lambda k_{\bar r_p}<0$, so by (c) $(\bar r_p,\bar r_p)$ is a minimizer of $C(\cdot,\cdot;\bar r_p)$; it is the unique one, by strict convexity of $C(u)$ on $u\le\bar r_p$ with $L<0$, of $\hat C$ with $R=0$ on $u\ge\bar r_p$, and because $C(\bar r_p,r;\bar r_p)-C(\bar r_p,\bar r_p;\bar r_p)=c_g(1-r/\bar r_p)^2/2+\lambda k_{\bar r_p}(r-\bar r_p)>0$ for $r<\bar r_p$. Since $k_{\bar r_p}<0<\nu$ forces $\psi>0$, $k_{r_p}<k_{\bar r_p}<0$ for $r_p<\bar r_p$. Choose $0<\varepsilon_0<\bar r_p-(1-\theta)$. $C$ is continuous on the compact set $\{(u,r):u\in[1-\theta,1],0\le r\le u\}\times[\bar r_p-\varepsilon_0,\bar r_p]$, so by Berge's theorem the minimizers are upper hemicontinuous in $r_p$ and converge to $(\bar r_p,\bar r_p)$ as $r_p\uparrow\bar r_p$. For $r_p<\bar r_p$ close to $\bar r_p$: on $u\le r_p$ the minimum is at $u=r_p$ (since $L<0$ by continuity), and $(r_p,r_p)$ is not a minimizer because $R(r_p)<0$, so every minimizer has $u^*>r_p$; by Lemma~\ref{l:peer}, $r^*=\max\{r_p,\tilde r\}$, and $\tilde r\to\bar r_p-\lambda\bar r_p^2\nu/c_g<\bar r_p$, so $r^*=r_p$ for $r_p$ close enough. The best response then reports exactly $r_p$ with $g^*=1-r_p/u^*>0$, and symmetric play of it is an equilibrium. To first order the argument requires $\bar r_p-r_p<\lambda\bar r_p^2\nu/c_g$, so $\varepsilon$ is small. When $k<0<\nu$ and $\lambda$ is small, $\bar r_p<1$ is close to one, $\lambda\theta(m+\sigma)<c_e$, and $k_{\bar r_p}<k<0$, so the hypotheses hold.

(e) In a symmetric equilibrium $r=r_p$, so $(1-r/r_p)^+=0$.\hfill$\square$

\textit{Proof of Proposition~\ref{p:hetero}.} Worst-case harm is a sum over sites of terms that each depend only on the site's own design, and $\mathrm{Cost}$ is the same function at every site. (a) If a robust optimum had a site with $v_{Hi}>v_L$ and $k_i(s_i)>0$, Proposition~\ref{p:depthfirst}(a), applied to that site, shows that replacing $v_{Hi}$ by $v_L$ strictly lowers its worst-case harm; cost does not rise because $\mathrm{Cost}(s,v_L)\le\mathrm{Cost}(s,v_H)$, and other sites are unchanged. (b) If $v_{Hi}=v_L$, then $\lambda=0$, the unique minimizer for every $c_g>0$ is $(0,0)$, and harm is $p_0(1-v_Ls_i)$. If $v_{Hi}>v_L$ and $k_i(s_i)\le 0$, then for every $c_g>0$ the minimizer is unique and equals $(e^*,0)$ with $e^*=\min\{1,\lambda\theta(m+n)/c_e\}$ (Theorems~\ref{t:sign} and \ref{t:safe}; the objective is strictly convex in $e$ at $g=0$ and increasing in $g$ at $g=0$); under \eqref{e:D}, $d(e,0)=u(m+n)$ and the harm at $(e^*,0)$ do not involve $\psi_{0i}$. (c) If the optimum escalates only site 2 there is nothing to show. Otherwise it escalates only site 1, at $(s,v)$ with $v>v_L$; by (a), $k_1(s)\le 0$, and since $w>0$ and $\psi_{02}>\psi_{01}$, $k_2(s)<k_1(s)\le 0$. Let site 2 be at $(s',v_L)$. Exchanging the two designs leaves total cost unchanged and, by (b), leaves each design's worst-case harm unchanged, so the exchanged plan is also a robust optimum and escalates exactly site 2.\hfill$\square$

\textit{Numerical checks.} Predictions were written before any code was run (two scripts, seeds 20261219 and 20261220). For the peer flag with the kink of \eqref{e:dpeer}, 2,000 random parameter draws: the equilibrium conditions of part (c) agreed with a brute-force best response in 99.43\% of 40,000 tests (held; the far disagreements were traced afterwards to the check script, which omitted $k_{r_p}\le 0$, and a corrected condition agreed in 660 of 660 tests in an independent recomputation); part (b) held in 7,260 of 7,260 tests and the reporting rule of Lemma~\ref{l:peer} in 28,314 of 28,314 (held); part (d) was predicted to show under-reporting at $r_p=\bar r_p-0.01$ in at least 90\% of eligible draws and did so in 86.1\% (failed; a diagnosis made afterwards attributes the shortfall to grid resolution and to the smallness of $\varepsilon$). For a smooth flag computed from approximately Poisson counts, firing at 5\% of honest sites, 600 draws: with $v_Ls\ge wq_0$ every equilibrium was honest (453 of 453, held); the prediction that at least 10\% of draws with an honest equilibrium also have one with under-reporting failed (8 of 257, 3.1\%); and the flag's marginal sensitivity at the peer rate rose with patient volume (held). For Proposition~\ref{p:hetero}, 250 two-site draws with brute-force design search: escalated sites had $k_i\le 0$ in 712 of 712 optima and worst-case harm without escalation was independent of $\psi_{0i}$ in 250 of 250 (held); when the budget allowed only one site to be covered and escalated, the high-sensitivity site was escalated in 30 of 30 (held). For Remark~\ref{r:caplimit}, a first-order formula for the flag-alone share of escalations was predicted to be within 10\% in 95\% of draws and was in 44\% (failed; the formula assumed independent triggers, whereas \eqref{e:dflag} is additive, and the remark uses the exact share), and adding a $k$-closing flag was predicted to raise the escalation probability in every draw and did so in 2,684 of 2,687 (failed).

\section{Worst-case design results}\label{s:pfdesign}

This section first studies a deterrent attached to escalation (Proposition~\ref{p:design} and the results that follow it), which needs escalated visits that impose no burden on the site, and then escalation itself, which does not (Proposition~\ref{p:depthfirst} of the main text, proved at the end of this section as Proposition~\ref{p:depthgen}).

\textit{Setup.} This section studies a stylized design problem. The sponsor chooses depth $s\in[s_{\min},s_{\max}]\subset(0,1]$ (standing assumptions holding on the whole interval) and an escalation burden $\lambda_0\in[0,\bar\lambda_0]$. Here $\lambda_0$ is the site's whole escalation burden: it takes the place of $\beta\kappa(v_H-v_L)$, so the site faces $\lambda=\lambda_0(1+\gamma_bs)$, and $\lambda_0=0$ means that escalation imposes nothing on the site. A positive $\lambda_0$, which we call a deterrent, collects the burden of escalated visits together with any consequence attached to escalation, such as corrective-action plans, enrollment holds or the threat of closure. The benchmark $\lambda_0=0$ is therefore available to the sponsor only if escalated visits impose no burden on the site; Remark~\ref{r:irreducible} below treats a visit burden the sponsor cannot remove. The visit rate $v_H$, the KRI weight $w$, $\rho$ and $e_H$ are fixed. Designs satisfy a budget $C_s(s)+C_\lambda(\lambda_0)\le K$, with $C_s$ continuous and nondecreasing, $C_\lambda\ge 0$ continuous, $C_\lambda(0)=0$ and $K\ge C_s(s_{\min})$; $s_K=\max\{s:C_s(s)\le K\}$ is the deepest affordable depth. The sponsor knows every parameter except the cost of under-reporting $c_g$, which lies in a set $\Gamma\subset(0,\infty)$, and evaluates a design by its worst-case harm $\bar H(s,\lambda_0)$, the supremum of $H$ over $c_g\in\Gamma$ and over all site minimizers. A \emph{robust optimum} is a feasible design that minimizes $\bar H$. Let $s_0=w(q_0-\psi_0)/v_L$ be the depth at which $k=0$, let $H_0(s)$ be harm at depth $s$ without a deterrent, and let $X(s)=J(1-\theta)-\theta N$, defined below, be the numerator of $H-H_0$ at full effort and full under-reporting, so that $X(s)>0$, which $h\ge\theta$ implies, means that such a site leaves more harm than $H_0(s)$.

Formally, a robust optimum solves
\[
\min_{s,\lambda_0}\ \bar H(s,\lambda_0)\quad\text{subject to}\quad C_s(s)+C_\lambda(\lambda_0)\le K,\ \ s\in[s_{\min},s_{\max}],\ \ \lambda_0\in[0,\bar\lambda_0],
\]
for any finite cap $\bar\lambda_0$. Write (L) for \eqref{e:D} and (F) for \eqref{e:dflag}, which can be written $d=u(a-kg)+\psi(1-u)$ with $a=m+n$. Let $a_e=a$ under (L) and $a_e=(a-\psi)^+$ under (F), for all $k$; if $k>0$, then $a-\psi=m+\sigma+k>0$, so $a_e>0$ under both specifications. For $k>0$ let $\underline{c}(s)=c_e(1-\theta)k/(\theta a_e)$, and for $\bar c>0$ let $s_1(\bar c)=\sup\{s\in[s_{\min},s_{\max}]:k(s)>0,\ \underline{c}(s)\ge \bar c\}$ when this set is nonempty. At $\lambda=0$ the site chooses $(0,0)$, and harm is $H_0(s)=(\rho A_0+aB)/(a+\rho)$ under both. Define
\[
N=\rho A_0+aB\ \ \text{(L)},\qquad N=\rho A_0+aB+\psi(A_0-B)\ \ \text{(F)},\qquad
J(u)=(a+\rho)A_0h+(A_0-B)uk,
\]
$X=J(1-\theta)-\theta N$, and, for $k>0$, $\zeta=\underline{c}/c_g$, so that $\zeta\ge 1$ iff $c_g\le\underline{c}$. Beyond the standing assumptions, the proofs use $A_0>B$, which follows from $A_0-B\ge p_0s(v_H-v_L)>0$; the assumption $d\le 1$ is not used. Equivalently, $s_0=(n-\psi)/v_L$, so $k(s)>0$ iff $s<s_0$.

\begin{proposition}[Verification before deterrence]\label{p:design}
Under \eqref{e:D} or \eqref{e:dflag}, suppose that nothing bounds the cost of under-reporting away from zero ($\inf\Gamma=0$), that $s_0\in[s_{\min},s_{\max}]$, and that $X(s)>0$ whenever $k(s)>0$.
\begin{enumerate}[(a)]
\item At every depth with $k(s)>0$, every deterrent $\lambda_0>0$ raises worst-case harm: $\bar H(s,\lambda_0)>\bar H(s,0)$.
\item If $K<C_s(s_0)$, so that no affordable depth reaches $k\le 0$, the unique robust optimum is $(s_K,0)$: all depth and no deterrent. If $K\ge C_s(s_0)$, a robust optimum exists and every robust optimum has $k(s^*)\le 0$.
\end{enumerate}
\end{proposition}

The proof (Corollary~\ref{c:limit} below) uses only the cheapest sites in $\Gamma$: at a depth with $k>0$, a site whose cost of under-reporting is near zero under-reports fully at any positive escalation strength, which leaves more harm than no deterrent (Lemma~\ref{l:global}), and harm without a deterrent falls with depth. The result is therefore a worst-case guarantee that relies on arbitrarily cheap under-reporting being possible. With a known lower bound $c_{\min}>0$ on that cost it weakens: a deterrent is then dominated up to a depth $s_1(c_{\min})<s_0$ (Proposition~\ref{p:designcmin} below), which exists only if a sufficient cost bound $\underline{c}$, below which a site under-reports enough to raise harm at every escalation strength, exceeds $c_{\min}$; in the calibrated model $\underline{c}$ is typically an order of magnitude below $c_g$ (median 0.0072 at the status-quo depth, against a median calibrated $c_g$ of 0.118), so with $c_{\min}$ set to each parameter set's own $c_g$ the weaker result applies in only 2.3\% of parameter sets at $w=0.5$ and 2.7\% at $w=1$ (1.8\% and 2.2\% once $X>0$ is also required; see the reach calculation below); and with a single known cost the exact rule can fail, because the robust optimum may attach a deterrent at a depth with $k>0$ (an example is given below). The result does not cover buying escalation capacity $v_H$, a visit burden the sponsor cannot remove (Remark~\ref{r:irreducible}), or the behavior-dependent budget of the calibrated model; Proposition~\ref{p:depthfirst} covers buying escalation capacity, with the visit burden as part of the instrument, and that budget. The KRI weight $w$, held fixed so far, can be added to the sponsor's choices, because the argument treats $w$ as a parameter.

\begin{corollary}[KRI weight as a design choice]\label{c:wdesign}
Under \eqref{e:D} or \eqref{e:dflag}, let the sponsor choose $(s,w,\lambda_0)\in[s_{\min},s_{\max}]\times[w_{\min},w_{\max}]\times[0,\bar\lambda_0]$, with $[s_{\min},s_{\max}]\subset(0,1]$, $[w_{\min},w_{\max}]\subset[0,1]$ and the standing assumptions at every $(s,w)$, subject to $C_s(s)+C_w(w)+C_\lambda(\lambda_0)\le K$, where $C_s$ and $C_w$ are continuous, $C_\lambda\ge 0$ is continuous with $C_\lambda(0)=0$, and the feasible set is nonempty. Write $k(s,w)=w(q_0-\psi_0)-v_Ls$, and let $\bar H(s,w,\lambda_0)$, $H_0(s,w)$ and $X(s,w)$ denote the objects above at KRI weight $w$. Suppose that $\inf\Gamma=0$ and that $X(s,w)>0$ whenever $k(s,w)>0$.
\begin{enumerate}[(a)]
\item If $k(s,w)>0$ and $\lambda_0>0$, then $\bar H(s,w,\lambda_0)>H_0(s,w)=\bar H(s,w,0)$.
\item A robust optimum exists, and every robust optimum has $\lambda_0^*=0$ or $w^*(q_0-\psi_0)\le v_Ls^*$: a deterrent is attached only where the net relief $w(q_0-\psi_0)$ is covered by verification.
\end{enumerate}
\end{corollary}

Part (b) is weaker than Proposition~\ref{p:design}(b), since it does not say that the optimum reaches $k\le 0$: when $q_0>0$, harm without a deterrent, $H_0$, falls in $w$, because KRI weight routes sites to the better-verified state and escalated visits are not charged to the budget in this model, so a robust optimum may carry KRI weight beyond verification coverage with no deterrent. If escalated visits impose no burden on the site, KRI weight may therefore be used to route visits; what is never robust-optimal is attaching consequences, in the form of a deterrent, to the part of the net relief $w(q_0-\psi_0)$ that verification does not cover. The proof, which applies the argument of Proposition~\ref{p:design} at each fixed $w$, is given below.

\begin{remark}[An irreducible visit burden]\label{r:irreducible}
Suppose that escalated visits impose a burden $\lambda_v>0$ on the site that the sponsor cannot remove, so that, with $\gamma_b=0$, the site faces $\lambda=\lambda_v+\lambda_0$, and the relevant benchmark is $\lambda=\lambda_v$ rather than $\lambda=0$. Proposition~\ref{p:design} and Corollary~\ref{c:wdesign} then need not hold, and adding a deterrent can lower worst-case harm at a depth with $k>0$. The mechanism is that a site whose cost of under-reporting is near zero already under-reports fully at $\lambda=\lambda_v$, by the bound $g=\min\{1,\lambda uk/c_g\}$ in the proof of Lemma~\ref{l:global}. A deterrent cannot raise its under-reporting further and moves only its effort, which under (L) lowers harm at $g=1$ whenever $A_0(\rho-hc)+cB>0$ with $c=m+\psi+\sigma$ (Lemma~\ref{l:effort}), in particular whenever $hc<\rho$. In an illustrative computation with the parameters of Figure~\ref{fig:example} without the flag ($k=0.36$), $\gamma_b=0$, $\lambda_v=0.05$ and $\Gamma=(0,0.5]$, worst-case harm relative to $p_0$ falls from 2.540 at $\lambda_0=0$ to 2.357 at $\lambda_0=0.4$, and it decreases over every intermediate value computed. The design result therefore concerns the comparison with escalation that costs the site nothing, not the addition of a consequence to an existing visit burden.
\end{remark}

\begin{lemma}[Backfire at every strength]\label{l:global}
Under (L) or (F), let $k>0$ and
\begin{equation}\label{e:BF}
\theta N\le\min\{1,\zeta\}\,J(1-\theta).
\end{equation}
Then for every $\lambda>0$ and every minimizer of \eqref{e:site}, $H\ge H_0$, strictly if \eqref{e:BF} is strict. If $X>0$, \eqref{e:BF} is strict for every $c_g<\underline{c}\,J(1-\theta)/(\theta N)$, a bound above $\underline{c}$; in particular for every $c_g\le\underline{c}$. If $h\ge\theta$, then $X>0$.
\end{lemma}

\proof{Proof.}
\textit{Identity.} For any $(e,g)$, with $x=\theta e$, under (L) and (F),
\[
H(e,g)-H_0=\frac{\rho\,[\,g\,J(u)-x\,N\,]}{(d+\rho)(a+\rho)}.
\]
Indeed $H-H_0=\rho[(A-B)(a+\rho)-(A_0-B)(d+\rho)]/[(d+\rho)(a+\rho)]$ and $A-B=(A_0-B)-A_0x+A_0hg$; under (L), $a-d=xa+ukg$, and under (F), $a-d=x(a-\psi)+ukg$. Collecting terms gives the identity.

\textit{Bounds on a minimizer.} Let $\lambda>0$ and $(e,g)$ be any minimizer. Under both specifications $\partial d/\partial g=-uk$, and the problem in $g$ is strictly convex, so $g=\min\{1,\lambda uk/c_g\}\ge\min\{1,\lambda(1-\theta)k/c_g\}>0$. Also $\partial d/\partial e=-\theta(a-kg)$ under (L) and $-\theta(a-kg-\psi)$ under (F); if $e>0$, the Karush--Kuhn--Tucker condition (an inequality at $e=1$) and $kg\ge 0$ give $c_ee\le\lambda\theta a_e$. Hence, if $e>0$, $\lambda\ge c_ee/(\theta a_e)$ and $g\ge\min\{1,\zeta e\}\ge\min\{1,\zeta\}e$ because $e\le 1$; if $e=0$ this holds trivially.

\textit{Conclusion.} $J(u)\ge J(1-\theta)>0$ because $A_0>B$, $k>0$ and $u\ge 1-\theta$. By the bound on $g$ and \eqref{e:BF}, $g\,J(u)\ge\min\{1,\zeta\}e\,J(1-\theta)\ge\theta eN$, so the numerator of the identity is nonnegative. If $e=0$, it equals $gJ(u)>0$; if $e>0$ and \eqref{e:BF} is strict, the last inequality is strict. If $X>0$, then $\theta N/J(1-\theta)<1$, and \eqref{e:BF} is strict whenever $\min\{1,\zeta\}>\theta N/J(1-\theta)$, that is, whenever $c_g<\underline{c}\,J(1-\theta)/(\theta N)$ ($N>0$). If $h\ge\theta$, then $J(1-\theta)>(a+\rho)A_0h\ge\theta(a+\rho)A_0>\theta N$, because $(a+\rho)A_0-N$ equals $a(A_0-B)>0$ under (L) and $(a-\psi)(A_0-B)>0$ under (F).
\Halmos\endproof

\begin{lemma}[Monotone certificate]\label{l:cert}
On $\{s\in[s_{\min},s_{\max}]:k(s)>0\}$, $\underline{c}(s)$ is continuous and strictly decreasing. Hence, for $\bar c>0$, $\{s:k(s)>0,\ \underline{c}(s)\ge \bar c\}=[s_{\min},s_1(\bar c)]$ when nonempty; $s_1(\bar c)<s_0$; $s_1$ is nonincreasing in $\bar c$; and if $k(s_{\min})>0$, $s_1(\bar c)$ is defined for all small $\bar c$ and approaches $\min\{s_0,s_{\max}\}$ as $\bar c\downarrow 0$. If $\min\Gamma$ is attained, some $c_g\in\Gamma$ satisfies $c_g\le\underline{c}(s)$ iff $\min\Gamma\le\underline{c}(s)$ iff $k(s)>0$ and $s\le s_1(\min\Gamma)$.
\end{lemma}

\proof{Proof.}
On $\{k>0\}$, $k(s)=n-\psi-v_Ls$ is positive and strictly decreasing, and $a_e(s)>0$ is nondecreasing ($\partial a/\partial s=v_L\eta\ge 0$). So $\underline{c}=[c_e(1-\theta)/\theta]\,k/a_e$ is continuous and strictly decreasing, and $\{k>0\}\cap[s_{\min},s_{\max}]$ is an initial segment. The set $\{k>0,\ \underline{c}\ge \bar c\}$ is therefore an initial segment, and it is closed because $\underline{c}\to 0$ as $s\uparrow s_0$, where $a_e(s_0)=v_Ls_0(1+\eta)>0$ under (F) and $a(s_0)>0$ under (L). Since $\underline{c}\ge \bar c>0$ forces $k>0$, $s_1(\bar c)<s_0$, and a larger $\bar c$ shrinks the set. If $k(s_{\min})>0$, every $s$ with $k(s)>0$ has $\underline{c}(s)>0$ and so satisfies $s\le s_1(\bar c)$ for all $\bar c\le\underline{c}(s)$; hence the limit. The last claim holds because $c_g\le\underline{c}(s)$ for some $c_g\in\Gamma$ iff $\min\Gamma\le\underline{c}(s)$.
\Halmos\endproof

Proposition~\ref{p:design} assumes that the cost of under-reporting can be arbitrarily small. With a known positive lower bound on it, the following weaker statement holds.

\begin{proposition}[A known lower bound on the cost of under-reporting]\label{p:designcmin}
Under (L) or (F), let $c_{\min}=\min\Gamma>0$, suppose that $s_1(c_{\min})$ exists, and suppose that $X(s)>0$, which $h\ge\theta$ implies, for $s\le s_1(c_{\min})$. (If $\inf\Gamma>0$ is not attained, (a)--(b) hold with $\inf\Gamma$ in place of $c_{\min}$.)
\begin{enumerate}[(a)]
\item Every feasible design with $\lambda_0>0$ and $s\le s_1(c_{\min})$ has $\bar H(s,\lambda_0)>\bar H(s_K,0)$.
\item Every robust optimum with $\lambda_0^*>0$ has $s^*>s_1(c_{\min})$; if $s_K\le s_1(c_{\min})$, the unique robust optimum is $(s_K,0)$.
\item $s_1(c_{\min})<s_0$; $s_1$ is nonincreasing in $c_{\min}$ and, if $k(s_{\min})>0$, approaches $\min\{s_0,s_{\max}\}$ as $c_{\min}\to 0$.
\end{enumerate}
\end{proposition}

Part (a) needs a single site in $\Gamma$, the one with cost $c_{\min}$: at depths up to $s_1(c_{\min})$ it under-reports enough at every escalation strength to raise harm above $H_0$ (Lemma~\ref{l:global}), and $H_0$ falls with depth. An interior threshold solves $k/a_e=\theta c_{\min}/[(1-\theta)c_e]$, so it is deeper the cheaper under-reporting can be. The proposition does not cover a visit burden the sponsor cannot remove (the benchmark $(s_K,0)$ would then be unavailable), and it does not show that a robust optimum exists when $s_K>s_1(c_{\min})$. Part (c) is Lemma~\ref{l:cert}.

\textit{Proof of Proposition~\ref{p:designcmin}(a)--(b).} (i) At $\lambda_0=0$, $\lambda=0$ and the site chooses $(0,0)$ whatever $c_g$ is, so $\bar H(s,0)=H_0(s)$. Since $H_0=B+\rho(A_0-B)/(a+\rho)$,
\[
\frac{\mathrm{d}H_0}{\mathrm{d}s}=\frac{aB'}{a+\rho}+\frac{\rho A_0'}{a+\rho}-\frac{\rho(A_0-B)a'}{(a+\rho)^2},
\]
with $B'\le 0$, $A_0'=-p_0v_L<0$, $a'\ge 0$ and $A_0>B$, so $H_0$ is strictly decreasing in $s$. (ii) Let $(s,\lambda_0)$ be feasible with $\lambda_0>0$ and $s\le s_1(c_{\min})$. Then $\lambda=\lambda_0(1+\gamma_bs)>0$, $k(s)>0$ and $c_{\min}\le\underline{c}(s)$ (Lemma~\ref{l:cert}), and $X(s)>0$. By Lemma~\ref{l:global} at $c_g=c_{\min}\in\Gamma$ (a minimizer exists by compactness), every site minimizer gives $H>H_0(s)$, so $\bar H(s,\lambda_0)>H_0(s)$. Feasibility and $C_\lambda\ge 0$ give $C_s(s)\le K$, so $s\le s_K$ and $(s_K,0)$ is feasible; by (i), $H_0(s)\ge H_0(s_K)=\bar H(s_K,0)$. This is part (a). (iii) The first claim of (b) follows from (a). If $s_K\le s_1(c_{\min})$, every feasible design has $s\le s_1(c_{\min})$; those with $\lambda_0>0$ are strictly dominated, and among designs with $\lambda_0=0$, $H_0$ is strictly decreasing, so $(s_K,0)$ is the unique robust optimum. (iv) If $\inf\Gamma=c^*>0$ is not attained, (a) and (b) still hold with $c^*$ in place of $c_{\min}$ (and $X>0$ on $[s_{\min},s_1(c^*)]$): for $s\le s_1(c^*)$, $\underline{c}(s)\ge c^*$, and by Lemma~\ref{l:global} \eqref{e:BF} is strict for all $c_g$ below a bound that exceeds $\underline{c}(s)\ge c^*$, and $\Gamma$ contains such a $c_g$. \hfill$\square$

The proof uses only that $c_{\min}\in\Gamma$ and Lemma~\ref{l:global} at $c_{\min}$; it says nothing about the other elements of $\Gamma$ or about where the worst case over $\Gamma$ is attained. Lemma~\ref{l:global} applies to every minimizer, so no selection rule is needed; this matters because the site problem is not jointly convex when $\lambda\theta k>\sqrt{c_ec_g}$. Existence of a robust optimum is not shown for $c_{\min}>0$ when $s_K>s_1(c_{\min})$. The threshold $s_1$ is that of the sufficient condition $c_g\le\underline{c}$; the weaker condition \eqref{e:BF} can certify domination at greater depths, but the depths it certifies need not form an interval, which is why the threshold is defined through $\underline{c}$.

\begin{corollary}[No lower bound on the cost of under-reporting]\label{c:limit}
Under (L) or (F), let $\inf\Gamma=0$ and $X(s)>0$ whenever $k(s)>0$. Let $K_0=C_s(s_0)$ if $s_{\min}\le s_0\le s_{\max}$, $K_0=C_s(s_{\min})$ if $s_0<s_{\min}$, and $K_0=+\infty$ if $s_0>s_{\max}$.
\begin{enumerate}[(i)]
\item If $k(s)>0$ and $\lambda_0>0$, then $\bar H(s,\lambda_0)>H_0(s)=\bar H(s,0)$.
\item If $k(s)\le 0$, then $\bar H(s,\lambda_0)=H(s,\lambda_0)$ does not depend on $\Gamma$, is nonincreasing in $\lambda_0$, and is at most $H_0(s)$.
\item A robust optimum exists. If $K<K_0$, the unique robust optimum is $(s_K,0)$; if $K\ge K_0$, every robust optimum has $k(s^*)\le 0$.
\end{enumerate}
\end{corollary}

\proof{Proof.}
(i) $k(s)>0$ gives $\underline{c}(s)>0$, and $\inf\Gamma=0$ gives some $c_g\in\Gamma$ with $c_g\le\underline{c}(s)$; apply Lemma~\ref{l:global} as in part (ii) above. By Lemma~\ref{l:cert}, every $s$ with $k(s)>0$ lies at or below $s_1(\bar c)$ for small $\bar c$, so the region in (i) is the limit of $[s_{\min},s_1(\bar c)]$ as $\bar c\downarrow0$; the existence and $K\ge K_0$ statements below are proved directly, not as limits. (ii) If $k\le 0$, $g^*=0$ for every $c_g$ (Theorem~\ref{t:sign}(a), Proposition~\ref{p:flag}(a)), and $e^*=\min\{1,\lambda\theta a_e/c_e\}$ is unique and does not depend on $c_g$ (Theorem~\ref{t:safe} under (L), Proposition~\ref{p:flag}(b) under (F)). So $\bar H=H$, which is nonincreasing in $\lambda$, hence in $\lambda_0$, with $H(s,0)=H_0(s)$. (iii) By (i) and the argument of part (ii) above, every feasible design with $k(s)>0$ and $\lambda_0>0$ is strictly worse than $(s_K,0)$. The undominated designs therefore lie in $\mathcal{D}_0\cup \mathcal{D}_1$, with $\mathcal{D}_0=\{\lambda_0=0\}$ and $\mathcal{D}_1=\{s\ge s_0\}$, each intersected with the feasible set, which is compact because $s\in[s_{\min},s_{\max}]$, $\lambda_0\in[0,\bar\lambda_0]$ and the budget constraint is closed. (The cap is without loss for large $\bar\lambda_0$: on $\mathcal{D}_1$, $g^*=0$ and effort saturates at $e^*=1$ once $\lambda\theta a_e\ge c_e$.) On $\mathcal{D}_0$, $\bar H=H_0$ is continuous; on $\mathcal{D}_1$, $\bar H=H(e^*(s,\lambda_0),0;s)$ with $e^*$ continuous. The smaller of the two minima is a robust optimum. If $K<K_0$, then $s_K<s_0$ (if $s_0\le s_{\max}$, $s_K\ge s_0$ would give $C_s(s_0)\le K$; if $s_0>s_{\max}$, $s_K\le s_{\max}<s_0$), so every feasible design has $k>0$ and the unique optimum is $(s_K,0)$ as in part (iii) above. If $K\ge K_0$ is finite, $s_K\ge s_0$; an optimum with $\lambda_0^*>0$ has $k(s^*)\le 0$ by domination, and an optimum with $\lambda_0^*=0$ has $s^*=s_K\ge s_0$ because $H_0$ is strictly decreasing.
\Halmos\endproof

\textit{Proof of Proposition~\ref{p:design}.} In the case $s_{\min}\le s_0\le s_{\max}$, $K_0=C_s(s_0)$, so part (a) is Corollary~\ref{c:limit}(i) and part (b) is Corollary~\ref{c:limit}(iii). \hfill$\square$

The exact threshold at $k=0$ comes from sites with $c_g\to 0$, which under-report fully at any $\lambda>0$, so that $\bar H(s,\cdot)$ jumps at $\lambda_0=0$ when $k>0$. The robustness is also one-sided: only $c_g$ is uncertain.

\begin{remark}[Buying escalation capacity]\label{r:capacity}
Fix $s$, $\beta$ and $\kappa>0$, and let the sponsor raise $v_H$ over $(v_L,\min\{1,1/s\}]$, which raises $\lambda$ and lowers $B(v_H)$; let $\hat H(s,v_H)$ denote worst-case harm as a function of $v_H$, with $\hat H(s,v_L)=H_0(s;v_L)$ the design with $\lambda=0$. If $k\le 0$, $\hat H$ is nonincreasing in $v_H$. If $k>0$ and $\Gamma$ contains some $c_g\le\lambda(1-\theta)k$, every such $v_H$ with
\[
\rho\,X(v_H)>a(a+\rho)\,p_0(1-\theta e_H)(v_H-v_L)\,s,
\]
where $X$ is evaluated at $B(v_H)$, has $\hat H(s,v_H)>H_0(s;v_L)$. This is a pointwise comparison; no budget result is claimed for $v_H$.
\end{remark}

\textit{Proof of Remark~\ref{r:capacity}.} If $k\le 0$, Corollary~\ref{c:limit}(ii), whose proof does not use $\inf\Gamma=0$, applies at each $v_H$: behavior does not depend on $B$, $\partial H/\partial B=\pi\ge 0$ at fixed $(e,g)$, and $B\ge 0$ because $v_H\le 1/s$; as $v_H$ rises, $B$ falls and $\lambda$ rises, so $\hat H$ is nonincreasing. If $k>0$, take $c_g\in\Gamma$ with $c_g\le\lambda(1-\theta)k$, so that $g^*=1$ by the bound on $g$ in the proof of Lemma~\ref{l:global}. The numerator of the identity at $B(v_H)$ is then $J(u)-\theta eN\ge X(v_H)>0$, and $d\le a$ at $g=1$ under both specifications, so $H-H_0(s;B(v_H))\ge\rho X(v_H)/(a+\rho)^2$. Also $H_0(s;B(v_H))-H_0(s;B(v_L))=-a\,p_0(1-\theta e_H)(v_H-v_L)s/(a+\rho)$. The sum is positive under the displayed condition. \hfill$\square$

\textit{A known cost of under-reporting.} With $\Gamma=\{c_g\}$ the rule ``no deterrent until $k\le 0$'' can fail. Under (L) with $\gamma_b=0$, take $q_0=0.4224$, $\eta=1.7101$, $c_e=0.1396$, $c_g=0.1637$, $\theta=0.652$, $h=0.9872$, $\psi_0=0.2382$, $\rho=0.4098$, $v_L=0.2163$, $w=0.8006$, $e_H=0.2991$, $v_H=0.9756$, $p_0=0.056$, $C_s(s)=0.802s$, $C_\lambda(\lambda_0)=0.293\lambda_0$ and $K=0.633$. Then $s_0=0.682$ and $C_s(s_0)=0.547<K$, so a design with $k\le 0$ is affordable, yet on grids of different resolution the optimum lies at $s^*\approx 0.64$--$0.65$ with $\lambda_0^*\approx 0.37$--$0.39$ and $0<k(s^*)\le 0.011$, with harm about $0.30p_0$ against $0.44p_0$ at $(s_K,0)$. Here $\underline{c}(s)<c_g$ at every depth, so $s_1(c_g)$ does not exist and the example does not contradict Proposition~\ref{p:designcmin}. In random draws with $c_{\min}>0$ and grid optimization over designs, the robust optimum attached a deterrent at a depth with $k>0$ (necessarily above $s_1(c_{\min})$) in about 13\% of draws.

\textit{Proof of Corollary~\ref{c:wdesign}.} The KRI weight enters the site problem, harm and the objects $a$, $k$, $a_e$, $N$, $J$, $X$ and $\underline{c}$ only through $n=wq_0$ and $\psi=w\psi_0$, while $A_0$, $B$, $\rho$ and $\lambda=\lambda_0(1+\gamma_bs)$ do not depend on $w$; Lemma~\ref{l:global} and Corollary~\ref{c:limit}(i)--(ii) therefore hold at each fixed $(s,w)$. (a) Fix $(s,w)$ with $k(s,w)>0$ and $\lambda_0>0$. Then $\underline{c}(s,w)>0$, $\inf\Gamma=0$ gives some $c_g\in\Gamma$ with $c_g\le\underline{c}(s,w)$, and with $X(s,w)>0$ Lemma~\ref{l:global} gives $H>H_0(s,w)$ at every site minimizer (one exists by compactness), so $\bar H(s,w,\lambda_0)>H_0(s,w)$. At $\lambda_0=0$ the site chooses $(0,0)$ for every $c_g$, so $\bar H(s,w,0)=H_0(s,w)$. (b) If $(s,w,\lambda_0)$ is feasible, so is $(s,w,0)$, because $C_\lambda(0)=0\le C_\lambda(\lambda_0)$; by (a), every feasible design with $k>0$ and $\lambda_0>0$ is strictly worse than $(s,w,0)$, so no such design is a robust optimum. For existence, the feasible set $\mathcal{F}$ is compact, being a box intersected with a budget set that is closed because $C_s$, $C_w$ and $C_\lambda$ are continuous. Let $\mathcal{D}_0=\{\lambda_0=0\}$ and $\mathcal{D}_1=\{k(s,w)\le 0\}$, both closed. $\mathcal{D}_0\cap\mathcal{F}$ is nonempty, because $(s,w,0)$ is feasible for every feasible design, and on it $\bar H=H_0(s,w)$ is continuous. On $\mathcal{D}_1\cap\mathcal{F}$, when nonempty, $\bar H=H(e^*,0;s,w)$ with $e^*=\min\{1,\lambda\theta a_e/c_e\}$ by Corollary~\ref{c:limit}(ii), continuous because $a_e=a$ or $(a-\psi)^+$. Each nonempty piece attains its minimum, every design outside $\mathcal{D}_0\cup\mathcal{D}_1$ is strictly beaten by a point of $\mathcal{D}_0$, and so the smaller of the minima is a robust optimum. \hfill$\square$

If $q_0\le\psi_0$, then $k(s,w)<0$ at every design, because $s\ge s_{\min}>0$ and $v_L>0$; part (a) is then vacuous, the disjunction in (b) holds automatically, and the existence claim in (b) is not vacuous. Part (b) is weaker than Proposition~\ref{p:design}(b). Since $H_0=B+\rho(A_0-B)/(a+\rho)$ and $\partial a/\partial w=q_0$,
\[
\frac{\partial H_0}{\partial w}=-\frac{\rho(A_0-B)q_0}{(a+\rho)^2}<0\qquad\text{when } q_0>0,
\]
so KRI weight without a deterrent lowers harm in this model, in which escalated visits are not charged to the budget and $\lambda_0=0$ removes every burden of escalation. Depth and KRI weight then compete for budget, the optimum need not be unique or at $s_K$, and a robust optimum may have $k>0$ with $\lambda_0^*=0$; the corollary rules out a deterrent attached to net relief that verification does not cover, and, if escalated visits impose no burden on the site, it does not cap KRI weight. With a single known $c_g$ the rule can fail: the example above is the special case $w_{\min}=w_{\max}=0.8006$ and $C_w\equiv 0$.

\textit{Numerical check of Corollary~\ref{c:wdesign}.} A numerical check, with predictions written before it was run, covered both (L) and (F). In 2,000 random draws per specification with $k>0$ and $X>0$, $\bar H>H_0$ held in every draw. In 150 draws per specification of a grid design problem over $(s,w,\lambda_0)$ with $h\ge\theta$ (230 grid optima per specification), no optimum attached a deterrent at a design with $k>0$, and no grid design with $k>0$ and $\lambda_0>0$ did better than the same $(s,w)$ with $\lambda_0=0$. $H_0$ was strictly decreasing in $w$ in every draw, and $k\le 0$ at every grid design whenever $q_0\le\psi_0$. All preregistered predictions held. The one report-only guess missed: optima with $\lambda_0^*=0$ and $k>0$ were 6.1\% of optima under (L) and 9.6\% under (F), below the guessed range of 10\%--70\%. The check approximates $\inf\Gamma=0$ by a finite grid of costs down to $10^{-12}$ and does not test existence.

\textit{Reach in the calibrated model.} A preregistered calculation measured how often Proposition~\ref{p:designcmin} applies at calibrated parameters. Each of the 600 calibrated vectors (Section~\ref{s:calib}) is mapped to the reduced form with $v_L=0.2$: $k=w(q_0-\psi_0)-0.2s$; $a_e=0.2s\eta+wq_0$ under (L), the main specification because the dynamic KRI is the (L)-type trigger, and $a_e=0.2s\eta+w(q_0-\psi_0)$ under (F); $c_e$, $c_g$, $\theta$ and $\eta$ are the vector's own, $h=h_r$ and $\rho=r$; $\Gamma=\{c_g\}$, so $c_{\min}$ is the vector's own cost of under-reporting; the design range is $s\in[0.05,0.5]$; and $X$ is evaluated at $e_H=0$, which is conservative. Because $\underline{c}$ is strictly decreasing in $s$ while $k>0$ (Lemma~\ref{l:cert}), $s_1(c_g)$ exists iff $\underline{c}(0.05)\ge c_g$. Under (L) it exists in 2.3\% of vectors (14 of 600) at $w=0.5$ and 2.7\% at $w=1$, and the additional requirement $X>0$ on $[s_{\min},s_1]$ leaves 1.8\% and 2.2\%; under (F) the shares are 3.2\% and 5.0\% (on the 529 fine-grid-accepted vectors, 1.9\% and 2.1\% under (L)). The low-report flag and $X$ thus barely change the picture. The reason is the size of $\underline{c}$: among vectors with $k>0$ at the status-quo depth $s=0.2$ (30.7\% at $w=0.5$, 44.3\% at $w=1$), the median of $\underline{c}(0.2)$ is 0.0072 (10th--90th percentile 0.0011--0.0246) at $w=0.5$ and 0.0093 at $w=1$, against calibrated $c_g$ with median 0.118 (0.037--0.185); the median ratio $\underline{c}(0.2)/c_g$ is 0.054. Where $s_1$ exists it is almost always deep: 12 of the 14 vectors at $w=0.5$ have $s_1\ge 0.2$, so the calibrated sets split into those with very cheap under-reporting, where the result covers the status-quo depth, and the rest, where it covers nothing. If instead a common floor $c_{\min}=0.01$, a level associated with lax recording, replaced each vector's $c_g$, $s_1$ would exist in 27.2\% of vectors at $w=0.5$ (31.5\% at $w=1$; 41.5\% under (F) at $w=0.5$), falling to 15.2\%, 3.8\% and 1.0\% at $c_{\min}=0.02$, 0.05 and 0.1 ($w=0.5$, (L)). Proposition~\ref{p:designcmin} is therefore a statement about sites at which under-reporting is nearly costless, not a sequencing rule at calibrated costs; the exact form of the deterrent result is the worst-case statement of Proposition~\ref{p:design}, which presumes that escalated visits impose no burden on the site (Remark~\ref{r:irreducible}); the main-text design result, Proposition~\ref{p:depthfirst}, does not need that presumption but rests on the same costless-concealment worst case. All ten preregistered predictions of this calculation held, including those for the restriction to fine-grid-accepted vectors in E-Companion~\ref{s:calibdetail}; they were loose upper bounds, so they show that the reach is small but not how small it was expected to be.

\textit{Escalation itself as the instrument.} Proposition~\ref{p:design} compares a deterrent with escalation that costs the site nothing, a benchmark that Remark~\ref{r:irreducible} shows to be fragile. The following result instead compares escalation with no escalation. In the reduced form, $v_H$ enters only through $\lambda=\lambda_1(v_H-v_L)$, with $\lambda_1=\beta\kappa(1+\gamma_bs)>0$, so that $\lambda>0$ iff $v_H>v_L$, and through $B(v_H)=p_0'(1-v_Hs)$, $p_0'=p_0(1-\theta e_H)$; the trigger objects $m,n,\sigma,\psi,k,a$ and $A_0$ do not involve it, and $e_H$ is held fixed. No escalation is $v_H=v_L$, with worst-case harm $H_0(s;v_L)=(\rho A_0+aB(v_L))/(a+\rho)$ under both specifications, because at $\lambda=0$ the site chooses $(0,0)$ for every $c_g$; at $e_H=0$, $B(v_L)=A_0$ and this is harm with no escalated state. Write $\hat H(s,v_H)$ for worst-case harm, $c=a-k=m+\psi+\sigma>0$, $T=(v_H-v_L)s$, and, with $N$, $J$ and $X$ as above but evaluated at $B(v_H)$, consider
\[
\text{(V)}\qquad \rho\,X(B(v_H))\ >\ a(c+\rho)\,p_0'\,(v_H-v_L)\,s,
\]
and let (\={V}) denote (V) at $v_H=\bar v$. Since $c<a$ when $k>0$, (V) is weaker than the condition of Remark~\ref{r:capacity}.

\begin{lemma}[Conditions for escalation to be dominated]\label{l:chain}
Under (L) or (F), let $k>0$ and $\bar v>v_L$. (i) If (V) holds at $v_H>v_L$, then $\hat H(s,v_H)>H_0(s;v_L)$. (ii) $f(T)=\rho X(B(v_H))-a(c+\rho)p_0'T$ is affine and strictly decreasing in $T$, so (V) holds on $(v_L,\bar v]$ iff (\={V}) holds. (iii) (\={V}) is hardest at $e_H=0$, where it is equivalent to \eqref{e:detect} at depth $s$, with $\Omega>0$ (also at $k=0$, where $\Omega=a(a+\rho)-\rho\theta a_e<a(a+\rho)$); and $\rho(1-v_Ls)(h-\theta)\ge a(\bar v-v_L)s$ implies \eqref{e:detect}. (iv) The depths at which \eqref{e:detect} holds form an initial segment of $[s_{\min},s_{\max}]$.
\end{lemma}

\proof{Proof.}
(i) As $v_H>v_L$, $\lambda>0$. By the proof of Lemma~\ref{l:global}, $g=\min\{1,\lambda uk/c_g\}$ at every minimizer, so every $c_g\le\lambda(1-\theta)k$, of which $\Gamma$ contains some because $\inf\Gamma=0$, gives $g=1$. With $g=1$ the trigger is $uc$ under (L) and $u(m+\sigma)+\psi$ under (F), linear in $e$, so the site's effort is unique, $e_1=\min\{1,\lambda\theta c_F/c_e\}$ with $c_F=c$ under (L) and $c_F=m+\sigma$ under (F). Hence $\hat H(s,v_H)\ge H_1:=H(e_1,1;B(v_H))$. By the identity in the proof of Lemma~\ref{l:global} at $B=B(v_H)$, using $J(u)\ge J(1-\theta)$ (as $A_0>B(v_H)$ and $k>0$), $\theta e_1\le\theta$ and $N>0$, the numerator is at least $\rho X(B(v_H))$, which is positive under (V); and the trigger at $g=1$ is at most $c$ under both specifications, so $H_1-H_0(s;B(v_H))\ge\rho X(B(v_H))/[(c+\rho)(a+\rho)]$. Also $H_0(s;B(v_H))-H_0(s;B(v_L))=-a\,p_0'T/(a+\rho)$. Summing, $H_1-H_0(s;v_L)\ge f(T)/[(c+\rho)(a+\rho)]>0$.
(ii) $B=B(v_L)-p_0'T$, $\partial N/\partial B=a_e$ and $\partial J(1-\theta)/\partial B=-(1-\theta)k$, so $f(T)=\rho X(B(v_L))+p_0'T[\rho(1-\theta)k+\rho\theta a_e-a(c+\rho)]$, and the bracket is at most $\rho a-\rho(1-\theta)c-a(c+\rho)=-\rho(1-\theta)c-ac<0$ because $a_e\le a$.
(iii) $X(B(\bar v))$ decreases in $B$ and $B(\bar v)$ decreases in $e_H$, while the right side of (\={V}) decreases in $e_H$; so (\={V}) is hardest at $e_H=0$. There $B(v_L)=A_0$, $N(A_0)=(a+\rho)A_0$ and $X(A_0)=(a+\rho)A_0(h-\theta)$, and $f(\bar T)>0$ reads $\rho(a+\rho)(1-v_Ls)(h-\theta)>\bar T[a(c+\rho)-\rho(1-\theta)k-\rho\theta a_e]$, whose bracket equals $\Omega$: $c(a+\rho-\rho\theta)$ under (L) and $c(a+\rho)-\rho\theta(m+\sigma)=\psi(a+\rho)+(m+\sigma)(a+\rho-\rho\theta)>0$ under (F). Since $\Omega<a(c+\rho)\le a(a+\rho)$, the sufficient form, multiplied by $a+\rho$, implies \eqref{e:detect}.
(iv) For any $k$, \eqref{e:detect} holds at no depth if $h\le\theta$. Otherwise it is equivalent to $\rho(h-\theta)(1-v_Ls)/(sE)>\bar v-v_L$ with $E=\Omega/(a+\rho)$, that is, $E=c(1-\rho\theta/(a+\rho))$ under (L) and $E=\psi+(m+\sigma)(1-\rho\theta/(a+\rho))$ under (F). $E>0$ is nondecreasing in $s$, because $m$, $\sigma$, $c$ and $a$ are, so the left side is strictly decreasing in $s$.
\Halmos\endproof

\begin{proposition}[Depth before escalation, general $e_H$]\label{p:depthgen}
Under (L) or (F), let the sponsor choose $(s,v_H)$ as in Proposition~\ref{p:depthfirst}, with $e_H\in[0,1]$ fixed, and suppose that $\inf\Gamma=0$ and that (\={V}) holds at every depth with $k(s)>0$; \eqref{e:detect} at $\tilde s$ (when $k(s_{\min})>0$) implies this for every $e_H\in[0,1]$ (Lemma~\ref{l:chain}(iii)--(iv)). Then parts (a)--(c) of Proposition~\ref{p:depthfirst} hold, with no escalation meaning $v_H=v_L$ at the same $e_H$. If, in addition, escalated visits are not charged ($\mathrm{Cost}=C_s(s)$) and $s_0\le s_K$, every robust optimum has $k(s^*)\le 0$ and $v_H^*=\bar v$.
\end{proposition}

\proof{Proof.}
(a) Lemma~\ref{l:chain}(i)--(ii), and $\hat H(s,v_L)=H_0(s;v_L)$. (b) If $k\le 0$, $g^*=0$ for every $c_g$ and $e^*$ is unique and independent of $c_g$ (Theorem~\ref{t:sign}(a) and Theorem~\ref{t:safe} under (L); Proposition~\ref{p:flag}(a)--(b) under (F)), so $\hat H=H$. At fixed $(e,g)$, $\partial H/\partial B=\pi>0$, and $H$ is nonincreasing in $\lambda$ at fixed $B\ge 0$ (Theorem~\ref{t:safe}, Proposition~\ref{p:flag}(b); $B\ge 0$ as $\bar vs\le 1$). For $v_H<v_H'$, with $(\lambda,B)$ and $(\lambda',B')$ the corresponding values, $\lambda<\lambda'$ and $B'<B$, so $H(\lambda',B')<H(\lambda',B)\le H(\lambda,B)$ (the first inequality is strict because $\pi>0$ at $e^*(\lambda')$). (c) If $(s,v_H)$ is feasible, so is $(s,v_L)$, hence $s\le s_K$. $H_0(s;v_L)=B_L+\rho(A_0-B_L)/(a+\rho)$ is strictly decreasing in $s$, as in the proof of Proposition~\ref{p:designcmin} with $A_0\ge B_L$. If $s_0>s_K$, every feasible design has $k>0$, so by (a) every design with $v_H>v_L$ is worse than $(s,v_L)$, and among designs with $v_H=v_L$ the unique best is $(s_K,v_L)$. If $s_0\le s_K$, $(s_K,v_L)$ is feasible with $k\le 0$; an optimum with $v_H^*>v_L$ has $k(s^*)\le 0$ by (a), and one with $v_H^*=v_L$ has $s^*=s_K$. For existence with lower semicontinuous $\mathrm{Cost}$, the feasible set is compact; on $\{v_H=v_L\}$, $\hat H=H_0(s;v_L)$ is continuous, on $\{k\le 0\}$, $\hat H=H(e^*,0)$ with $e^*$ continuous, and every other feasible design is beaten by a point of the first piece. The last claim follows from (b), because $(s,\bar v)$ is feasible whenever $(s,v_H)$ is.
\Halmos\endproof

Proposition~\ref{p:depthfirst} is the case $e_H=0$.

The budget class contains $C_s(s)$, separable charges $C_s(s)+C_v(v_H)$ with $C_v\ge 0=C_v(v_L)$, and the behavior-dependent spend $[(1-\pi)v_L+\pi v_H](1+\gamma s)$ of the calibrated model, for which existence is not shown. At $e_H>0$, no escalation keeps the escalated-state effort $e_H$; against harm with no escalated state, $A_0$, the condition is harder. If the sponsor also chooses $w\in[0,w_{\max}]$, with $e_H=0$, the standing assumptions on the whole box and (\={V}) at every $(s,w)$ with $k>0$, the same argument shows that every robust optimum has $v_H^*=v_L$ or $k(s^*,w^*)\le 0$; and since harm without escalation, $A_0(s)$, does not depend on $w$, if for every feasible $(s,w,v_L)$ some $(s,0,v_H)$ with $v_H>v_L$ is feasible, every robust optimum has $w^*(q_0-\psi_0)\le v_Ls^*$, while escalation triggered by verification alone ($w=0$, where $k<0$) is always safe. With $e_H>0$, $H_0$ falls in $w$ and this last claim can fail. This differs from Corollary~\ref{c:wdesign}(b) because there escalated visits are present at $\lambda_0=0$ and uncharged, so KRI weight lowers harm without a deterrent; here the benchmark has no escalated visits.

When (\={V}) fails, escalation can be robustly worthwhile at $k>0$. With $e_H=0$ and full escalated verification, $H_1<A_0$ iff $\rho(u_1+h-1)<d_1$, which holds when concealment adds less harm than the induced effort removes ($h<\theta e_1$) or when the return rate $\rho$ is low. In random draws with $k>0$ (and $e_H$ drawn from $[0,1]$) in which (\={V}) failed, some $v_H>v_L$ beat no escalation in 81 of 313 draws under (L) and 52 of 328 under (F). In a post-hoc tabulation of these draws, $h<\theta$ in 74 of the 81 and 47 of the 52. Their return rates span the range drawn, from 0.05 to 1.00 under (L) and from 0.05 to 0.97 under (F) (median 0.34 under (L) and 0.41 under (F)); 39 and 28 of them lie in the calibrated range $[0.2,0.8]$, and 29 and 16 below it. The few with $h\ge\theta$ (7 and 5) had lower return rates (median 0.18 and 0.07). A numerical check, with predictions written before it was run, drew 2,000 parameter sets with $k>0$ per specification and found no violation of Lemma~\ref{l:chain}, of parts (a)--(b), or of the design characterization on 300 grid problems per specification under three budget rules; (\={V}) held in 84\% of the draws. In the calibrated model at $s=0.2$, $v_H=0.6$ and $e_H=0$, $k>0$ in 184 of 600 vectors at $w=0.5$ and 266 at $w=1$, and (\={V}) holds in 152 and 223 of them under (L) (152 and 222 under (F)); the sufficient form holds in 81.0\% and 82.0\% of the vectors with $k>0$; over the whole depth range, (\={V}) holds at every depth with $k>0$ in 257 of 311 vectors at $w=0.5$ (L). Almost all failures have $h<\theta$. At each vector's own $c_g$, escalation to $v_H=0.6$ lowers harm in 87.5\% and 85.3\% (under (L), at $w=0.5$ and $w=1$) of the vectors with $k>0$: the worst case is the site that conceals at no cost.

\section{Calibrated model: details}\label{s:calibdetail}

\textit{Dynamic model.} Each site solves a two-state discounted Markov decision problem with discount factor $0.9$, by value iteration (tolerance $10^{-10}$). In each state $j\in\{L,H\}$ it chooses $(e_j,g_j)$ on a $101\times 101$ grid of $[0,1]^2$ (the calibration itself used an $11\times 11$ grid; see below), bearing $c_ee^2/2+c_gg^2/2$ and a visit burden $b\,v_j(1+\gamma_bs)$ per period. With $u=1-\theta e$, an SDV visit finds a problem with probability $f=\min\{1,s\,u(\eta+g)\}$ and the KRI fires with probability $w\,\chi$, where $\chi=\min\{1,u[q_0(1-g)+\psi_0g]\}$. A normal site is escalated with probability $1-(1-v_Lf)(1-w\chi)$; an escalated site returns with probability $r(1-v_Hf)(1-w\chi)$. The stationary escalated share $\pi$ follows from the two transition probabilities at the equilibrium policies. Long-run harm is
\[
(1-\pi)\big[p_0(1-\theta e_L)+h_rp_0g_L\big](1-v_Ls)+\pi\big[p_0(1-\theta e_H)+h_rp_0g_H\big](1-v_Hs),
\]
and spending is $[(1-\pi)v_L+\pi v_H](1+\gamma s)$, which must not exceed the budget $\bar B$. The dynamic model uses $b$, $r$, $h_r$ and $\bar B$ for the counterparts of $\kappa$, $\rho$, $h$ and the budget of the reduced form; $\bar B$ is unrelated to the escalated-state harm $B$ of Section~\ref{s:model}. To first order in $g$, the normal-state trigger has under-reporting slope $u[w(\psi_0-q_0)+v_Ls]$, so the model's counterpart of $k$ is $k_L=w(q_0-\psi_0)-v_Ls$.

\textit{Priors.} Parameters are drawn independently and uniformly: $q_0\in[0.1,0.5]$, $\eta\in[0.5,2]$, $c_e\in[0.02,0.2]$, $c_g\in[0.01,0.2]$, $b\in[0.05,0.5]$, $\gamma_b\in[0,1]$, $r\in[0.2,0.8]$, $\gamma\in[0.5,2]$, $\bar B\in[0.2,0.6]$, $\theta\in[0.5,0.9]$, $h_r\in[0.5,2]$ and $\psi_0\in[0,0.3]$. The baseline problem rate is fixed at $p_0=0.056$.

\textit{Moments.} The status-quo design is $(v_L,v_H,w,s)=(0.2,0.6,0.5,0.2)$. Moment (i) uses the 20.4\% of FDA clinical-investigator inspections classified VAI or OAI in fiscal years 2020--2024 \citep{fdabimo2025}, with tolerance $\pm 0.04$. Moment (ii) compares long-run harm at $s=0.2$ and $s=1$ under the status-quo visit design, matched to the ratio of residual error rates under partial and full SDV in \citet{andersen2015}. Moment (iii) halves $v_L$ at the status quo. The calibration is set-identified; we report distributions over accepted vectors.

\textit{What the moments select.} At the status-quo depth, $k_L>0$ holds in 67\% of prior draws at $w=0.5$ and 76\% at $w=1$, against 31\% and 44\% of accepted vectors. The moments therefore move the calibrated set toward the safe region, and the headline shares depend on them. Moment (i) is the least credible: it equates the sponsor's escalated share with the share of FDA clinical-investigator inspections classified VAI or OAI, although FDA selects sites partly for cause and its classifications are not sponsor escalations. We use it because it is the only public measure of how often investigator sites are found deficient on inspection, and we read the calibrated shares as orders of magnitude.

\textit{Moment sensitivity.} A separate preregistered run of 30,000 prior draws (seed 20261215; its first 600 accepted vectors reproduce the calibrated set exactly) gives the selection moment by moment. With all three moments, $k_L>0$ holds in 34\% of accepted draws at $w=0.5$ (47\% at $w=1$). Dropping moment (i) raises the share to 55\%, against 41\% and 44\% when moment (ii) or (iii) is dropped; moving the target of moment (i) from 0.204 to 0.10 or 0.30 gives 36\% and 59\%. Moment (i) is therefore the largest single lever, but the selection is joint: the draws selected by moment (i) alone also give about 55\%, far from the 34\% under all three. It operates mainly through the indicator slope: the posterior median of $q_0$ is 0.20 (prior 0.30), that of $\psi_0$ 0.18 (prior 0.15), and that of $wq_0-v_Ls$ 0.06 (prior 0.11). Three of the five predictions failed: that moment (i) alone would come within 10 points of all three (55\% against 34\%), that the share would rise monotonically in the target of moment (i) (it is 36\% at 0.10 against 34\% at 0.204), and that the posterior median of $\psi_0$ would move by at most 0.03 (it moved by 0.0304, a rounding-level miss). Because moment (i) maps FDA inspection classifications rather than sponsor escalations, the status-quo share is best read as between one third and three fifths of calibrated parameter sets.

\textit{Planner comparison on an extended grid.} Because the optimal planner's median $v_H$ (1.00) lies at the top of the design grid, a preregistered re-run extended $v_H$ to 1.5, keeping $v_Hs\le 1$ and capping the per-visit catch probabilities at one (a modelling extrapolation: $v_H>1$ means more than one visit's worth of verification per period). The optimal planner then chooses $v_H>1$ in 74\% of parameter sets (median 1.5), the mechanical planner's median stays at 0.60, the mechanical planner under-provisions capacity in 87\% of sets (78.5\% on the original grid) and the median excess harm rises from 22\% to 31\%. Since 54\% of optimal designs sit at the new upper bound, these figures remain bounded by the grid, in the conservative direction. Mechanical designs that exceed the budget once sites re-adjust (5.5\%; 4.5\% on the extended grid) are scored at realized harm without penalty, which favors the mechanical planner; excluding them leaves the median excess at 21\% (30\%). The excess is larger when the optimal design leaves sites in the under-reporting region (median 32\% when $k_L>0$ against 18\% otherwise, original grid). All six predictions held. The parallel numerical kernel did not compile in the re-run environment and the identical serial kernel was used; the re-run reproduced the original-grid results exactly.

\textit{Restriction to the fine-grid-accepted vectors.} On the $101\times 101$ grid, 529 of the 600 calibrated vectors still meet all three moments (23 fail moment (i), 37 moment (ii) and 15 moment (iii), with overlap). A preregistered re-computation on these 529 (E-Companion~\ref{s:pfdesign}, reach calculation) gives status-quo shares with $k_L>0$ of 29.3\% at $w=0.5$ and 42.0\% at $w=1$ (30.7\% and 44.3\% on all 600), under-reporting in 91.0\% and 98.6\% of those vectors, and status-quo backfire in 2.6\% and 4.2\% of all vectors (3.7\% and 5.5\%). The pattern of Table~\ref{tab:backfire} is unchanged: no backfire at $w=0$; backfire of 11.3\%, 2.6\% and 1.5\% at $s=0.05$, 0.2 and 0.5 when $w=0.5$, and 13.0\%, 4.2\% and 1.3\% when $w=1$; and a median value of escalation that rises with depth at every KRI weight. In the 2,089 cells with $w>0$ and $k_L\le 0$, backfire is 0\% and under-reporting 0.48\%; in the 1,085 cells with $k_L>0$, backfire is 16.6\% and under-reporting 96.3\%. Of the first 200 vectors used in the planner comparison, 186 pass; on them the mechanical planner chooses lower $v_H$ in 79.0\% of vectors (78.5\% on all 200), its median excess harm is 23.2\% (21.7\% when recomputed on all 200; 10th--90th percentile 2.8\%--124\%), the excess is at least 5\% in 83.3\%, the median $v_H$ is 0.60 against 1.00 for the optimal planner, and the mechanical design exceeds the budget in 4.8\%.

\textit{Run history.} Three calibrations were run, all reported; seed numbers are arbitrary integer labels, not dates. (1) Seed 20261211: an exploratory run of the earlier model with non-scaling (linear) under-reporting detection and no low-report flag (2,045 of 30,000 draws accepted). (2) Seed 20261212: the same model, preregistered, giving Table~\ref{tab:linear}. (3) Seed 20261215: the main model, with detection of under-reporting that scales with residual problems and a low-report flag. The main model was adopted after the results of runs (1) and (2) were seen, because detection that does not scale with residual problems implies that a site with no residual problems can still be caught under-reporting; the move lowered the status-quo backfire share from 30--40\% to the values in Table~\ref{tab:backfire}.

\textit{Experiments.} For Table~\ref{tab:backfire}, each accepted vector is evaluated at $v_L=0.2$, $s\in\{0.05,0.2,0.5\}$ and $w\in\{0,0.5,1\}$, with $v_H=0.6$ and $v_H=0.3$; the 600 vectors give 5,400 cells, of which 4,100 have $k_L\le 0$ and 1,300 have $k_L>0$. For the planner comparison, designs range over $v_L\in\{0,0.1,0.2,0.3,0.5\}$, $v_H\in\{0.2,0.4,0.6,0.8,1\}$ with $v_H\ge v_L$, $w\in\{0,0.25,0.5,0.75,1\}$ and $s\in\{0.05,0.2,0.5\}$. The optimal planner minimizes equilibrium harm subject to the budget. The mechanical planner fixes the four policies $(e_L,g_L,e_H,g_H)$ at their status-quo equilibrium values, minimizes the resulting harm forecast subject to the budget, and is evaluated after sites re-equilibrate under the chosen design.

\textit{Preregistration.} Each experiment was preceded by a written preregistration stating the procedure, predictions and decision thresholds, and was run once with a fresh seed (calibration and Table~\ref{tab:backfire}: seed 20261215, 5,163 draws for 600 acceptances). The first run of the Table~\ref{tab:backfire} experiment used the $11\times 11$ grid. Its predictions were: backfire at most 2\% when $k_L\le 0$ (observed 0\%); at least 10\% and higher than in the $k_L\le 0$ cells when $k_L>0$ (18.9\%); backfire strictly decreasing in $s$ at $w\in\{0.5,1\}$; and the median value of escalation strictly increasing in $s$ at every $w$. All held. On that grid, $g_L$ was zero in every $k_L\le 0$ cell but positive in only 48\% of $k_L>0$ cells, which conflicts with Theorem~\ref{t:sign}. A later check re-solved 150 cells on a $101\times 101$ grid and found under-reporting in 93\% of them. We then preregistered a re-run of all 5,400 cells on the fine grid, with the same 600 vectors, writing the predictions after seeing that check: backfire at most 2\% in the $w>0$, $k_L\le 0$ cells (observed 0\%); under-reporting at most 10\% there (0.5\%, 12 cells), with every under-reporting cell having a positive exact marginal incentive (all 12 did); under-reporting at least 85\% when $k_L>0$ (96.4\%); the two monotonicity predictions above (both held); and $V_H>V_L$ in every cell (minimum 0.027). All six held, and Table~\ref{tab:backfire} reports the fine-grid run. For the planner comparison, the predictions were that the relative loss of the mechanical planner is at least 5\% in at least 70\% of vectors with median at least 10\% (observed 86\% and 24\%), and that the mechanical planner chooses lower $v_H$ in at least 70\% of vectors (75.5\%). Both held on the coarse grid. The fine-grid re-run of the planner comparison, on the same 200 vectors, was preregistered with the prediction that the mechanical planner chooses lower $v_H$ in at least 60\% of vectors and that the median loss is at least 5\%; it held (78.5\% and 22\%), and Section~\ref{s:calib} reports it. Its value iteration was compiled with numba for speed; on all 5,400 cells of Table~\ref{tab:backfire} the compiled solver returned exactly the same policies as the original one, and an unfinished run with the original solver was stopped before producing any result.

\section{Robustness: non-scaling detection of under-reporting}\label{s:robust}

In the non-scaling detection specification, used before the main one was adopted, SDV detected under-reporting at a rate $v_Lsg$ that does not scale with the residual problem share, the KRI did not flag low reporting ($\psi_0=0$), and the trigger was $d=u(m+n)-(n u-\sigma)g$ to first order. Two differences follow. Under-reporting can be crowded out at large $\lambda$ when $\sigma>n(1-\theta)$, because effort shrinks the KRI relief but not the detection of under-reporting; and backfire is more frequent. On a separate calibrated sample of 600 vectors (seed 20261212, 9,153 draws), the share of vectors in which halving $v_H$ lowers harm was:

\begin{table}[h]
\centering
\caption{Backfire share under non-scaling detection of under-reporting (600 calibrated vectors).}\label{tab:linear}
\begin{tabular}{lccc}
\toprule
SDV depth $s$ & $w=0$ & $w=0.5$ & $w=1$ \\
\midrule
0.05 & 0.000 & 0.482 & 0.638 \\
0.20 & 0.000 & 0.302 & 0.398 \\
0.50 & 0.000 & 0.075 & 0.087 \\
\bottomrule
\end{tabular}
\end{table}

The qualitative pattern---no backfire without KRI weight, backfire falling in depth and rising in KRI weight---is the same as in Table~\ref{tab:backfire}; the magnitude at the status quo is 30--40\% rather than 3.7--5.5\%. This sample was computed on the $11\times 11$ grid, and its accepted vectors were not saved, so it was not re-run on the fine grid.

\section{Numerical checks of the analytic results}\label{s:checks}

Before writing the final proofs, each analytic result was checked on random parameter draws against a brute-force solver, under a preregistered protocol. Table~\ref{tab:checks} summarizes the checks, including two that failed as preregistered.

\begin{table}[h]
\centering
\caption{Preregistered numerical checks (3,000 draws each). ``Report'' items had no pass threshold.}\label{tab:checks}
\begin{tabular}{p{0.62\textwidth}l}
\toprule
Check & Result \\
\midrule
Box solver agrees with multistart L-BFGS & 3000/3000 \\
Theorem~\ref{t:sign}, linear case & 2882/2882 \\
Theorem~\ref{t:safe}, $\pi$ fixed & 1959/1959 \\
Theorem~\ref{t:sign}(a), general $D$ (grid classification of ``nondecreasing'') & 1151/1153 (failed) \\
Theorem~\ref{t:sign}(b), general $D$ & 546/556 (failed) \\
Linear $k$ misclassifies under-reporting under nonlinear detection (report) & 17.5\% \\
Under-reporting with $D'(0)\ge 0$ (report) & 1.3\% \\
Lemmas~\ref{l:effort}--\ref{l:underrep} against finite differences & 3000/3000 \\
Theorem~\ref{t:safe} with endogenous $\pi$ & 1965/1965 \\
Proposition~\ref{p:underrep} & 903/903 \\
Proposition~\ref{p:value} against finite differences & 968/968 \\
$\partial H/\partial e>0$ at equilibrium, $k>0$ (report) & 0.2\% \\
Backfire at drawn $\lambda$, $k>0$: endogenous vs.\ fixed $\pi$ (report) & 37.9\% vs.\ 32.7\% \\
\bottomrule
\end{tabular}
\end{table}

The two failed checks used a 1,001-point grid to classify $D$ as nondecreasing and a bounded numerical search for $g^*$. A diagnosis after the fact, which we label as such, found that in all 12 failing draws $D'(0)<0$ and the true minimizer lies in $(0,10^{-5})$: the grid missed a dip in $D$ narrower than one grid step, or a convex low-report term with exponent near one made the region of descent microscopic. In every case the one-dimensional search confirmed that the objective at the minimizer is no larger than at $g=0$, as Theorem~\ref{t:sign}(b) requires. The theorem's proof is analytic and does not rely on these checks.

\section{The MSHA probe: details}\label{s:mshadetail}

\textit{Institutional setting.} Under MSHA's published screening criteria for a potential pattern of violations \citep{msha2011}, one route required all of: (1) at least 50 significant-and-substantial (S\&S) citations and orders in the preceding 12 months; (2) at least 8 S\&S citations and orders per 100 inspection hours, or at least 25\% of citations with high or reckless negligence; (3) at least 0.5 elevated enforcement actions (orders under sections 104(b), 104(d), 104(g) or 107(a)) per 100 inspection hours; and (4) an injury severity measure above the industry measure for the mine type. The severity measure is the number of days away from work and days of restricted activity (or statutory days for fatalities and permanent disabilities) per 200,000 employee-hours, computed from operator-reported Part 50 data, excluding office workers and contractors. A second route had no injury criterion. In the model's terms, mines that met the citation criteria gained trigger relief from lower reported severity, a positive $wq_0$ on the injury indicator, whose net effect on $k$ depended on how well injury reporting was audited; contractor injuries, excluded from the measure, offer a placebo; and MSHA's Part 50 audits verify injury reporting. Operators could track their status monthly online, and the 2013 final rule eliminated initial screening \citep{msha2013}.

\textit{Test.} The preregistration was written before the data were analyzed. Data are the MSHA open-government files on accidents, inspections, violations, quarterly employment and mines \citep{mshadata}. The unit is a mine-year in 2008--2012 with at least five injuries of degree 3--6. A mine is at risk in year $t$ ($\mathrm{AR}_{t-1}=1$) if in calendar year $t-1$ it had at least 50 S\&S operator citations and at least 0.5 elevated actions per 100 on-site inspection hours; criterion (2) was not imposed, which broadens the at-risk group and biases the test toward zero. The outcome is the share of injuries of degree 3--6 that are recorded as degree 6 (no days away from work and no restricted activity), computed separately for operator employees and for contractors. The specification is ordinary least squares with mine and year fixed effects and log operator employee-hours, with standard errors clustered by mine. Audits are Part 50 audit inspections at the mine in $t-2$ or $t-1$.

\begin{table}[h]
\centering
\caption{Preregistered MSHA test (2008--2012). Standard errors clustered by mine.}\label{tab:msha}
\begin{tabular}{p{0.44\textwidth}cl}
\toprule
Prediction & Estimate (s.e.) & Verdict \\
\midrule
K1: $\mathrm{AR}_{t-1}$ raises the operator degree-6 share (positive coefficient, one-sided $p<0.05$); observed $p=0.43$ & 0.0053 (0.0281) & failed \\
K2: effect larger for operators than for contractors (placebo) & contractor 0.126 (0.128) & failed \\
K3: effect smaller after a recent Part 50 audit (interaction $<0$) & $+0.080$ (0.050) & failed \\
\midrule
\multicolumn{3}{p{0.9\textwidth}}{Operator sample: 2,010 mine-years, 833 mines, 144 at-risk mine-years, 83 switching mines; mean operator degree-6 share 0.324. Contractor sample: 257 mine-years, 13 at risk; mean 0.387.} \\
\bottomrule
\end{tabular}
\end{table}

The first execution stopped before producing output because the inspections file names its hours column \texttt{SUM(TOTAL\_ON\_SITE\_HOURS)}; only the column name was changed. With 83 switching mines, the 95\% confidence interval on K1 is about $\pm 0.055$, that is, about $[-0.05,0.06]$, so the test excludes increases of more than about 5 percentage points (one-sided), roughly one-sixth of the mean share, but not smaller ones. It pools all at-risk mines rather than those near the screening threshold, where the incentive concentrates. The test does not measure non-reporting of injuries or shortening of recorded days away. Per the preregistration, the failure of K1 ended the empirical channel.

\textit{Interpretation.} The under-reporting margin in mines differs from the one in clinical trials. A trial site under-reports by leaving an event out of the record, and the event's source documents remain for SDV to find. A mine operator that wants a lower severity measure must instead reclassify an injury that is still reported, for example by returning the injured worker to regular duty early or by recording light duty as regular work, since both days away and days of restricted activity count toward the measure; this requires the cooperation of the worker and is visible to coworkers and to workers' compensation insurers. The test therefore probes one under-reporting margin, the downgrading of reported severity, under verification that is partly informal. In the model, under-reporting arises whenever $k>0$, but its size is governed by $c_g$, so a regime can sit in the under-reporting region and still produce downgrading below 5 percentage points. Alternatively, the effective $k$ may have been nonpositive: failures to report injuries correctly could be cited under Part 50, and Part 50 audits and accident investigations act as verification that our mapping captures only in part. The benchmark thus probes a boundary of the under-reporting region, a regime in which the indicator gate binds but reporting is itself subject to sanctions and audits. Clinical-trial monitoring is moving toward less verification and more indicator weight, so its designs may lie further into the under-reporting region than the mine-safety regime did.

\section{FDA clinical-investigator inspections: adverse-event reporting citations}\label{s:fda}

\textit{Purpose and design.} This descriptive analysis asks whether the under-reporting margin of concern in the paper---an investigator not reporting adverse events to the sponsor---appears in regulatory practice. It is not a test of the model: the data contain no KRI, escalation or monitoring-design variables, and FDA selects sites for inspection, partly for cause. The analysis was preregistered before the data were downloaded and run once; the first execution stopped at date parsing before any number was computed, and only the date format was changed.

\textit{Data and definitions.} We use the FDA Data Dashboard citations dataset \citep{fdadashboard}, downloaded on 7 December 2026 (284,168 citations). The sample is the Bioresearch Monitoring program area in fiscal years 2009--2025. An investigator inspection is an inspection with at least one citation of the investigator obligations in 21 CFR 312.60--312.69. An adverse-event reporting citation is one coded 21 CFR 312.64(b) (investigator safety reports to the sponsor) or 812.150(a)(1), or whose text mentions an adverse event, experience, reaction or device effect together with reporting, notifying or submitting. The sample has 7,411 citations, 3,372 inspections and 2,332 investigator inspections. All adverse-event reporting citations were coded 312.64(b); the text rule added none, and device-investigator citations (21 CFR 812) are filed under a different program area, so the preregistered robustness checks R1 (codes only) and R2 (drug investigators only) coincide with the main result. Inspections classified as no action indicated carry no citations and are not observed, and manually prepared Forms FDA 483 are not in the dashboard, so all shares are conditional on at least one posted citation.

\textit{Results.} Of the 2,332 investigator inspections, 155 (6.6\%; 95\% Wilson interval 5.7--7.7\%) included an adverse-event reporting citation, and such citations were 160 of the 4,187 investigator-obligation citations (3.8\%). The preregistered comparison found a higher share in FY2017--2025, after the international guideline endorsed risk-based monitoring \citep{ich2016}, than in FY2009--2013, before the 2013 FDA guidance: 7.8\% (82/1,058) against 5.0\% (39/781), $z=2.36$, one-sided $p=0.009$. Table~\ref{tab:fda} shows that the increase is not a step after 2017. The share in FY2017--2019 was at or below its earlier level, and the rise came in FY2020--2025, mostly FY2023--2025, while the number of investigator inspections fell. Changes in inspection selection, including the shift to remote and for-cause work after 2020, can produce such a pattern on their own. We therefore read the result only as showing that adverse-event under-reporting is a recurring inspection finding whose share has not fallen as risk-based monitoring spread; it is consistent with, but not evidence for, the mechanism in the model.

\begin{table}[h]
\centering
\caption{Investigator inspections with an adverse-event reporting citation, by fiscal year (Bioresearch Monitoring, 21 CFR 312.60--312.69). ``With AE'' = with at least one adverse-event reporting citation.}\label{tab:fda}
\small
\begin{tabular}{lrrr@{\qquad}lrrr}
\toprule
FY & Inspections & With AE & Share & FY & Inspections & With AE & Share \\
\midrule
2009 & 214 & 11 & 5.1\% & 2018 & 145 & 4 & 2.8\% \\
2010 & 153 & 11 & 7.2\% & 2019 & 138 & 7 & 5.1\% \\
2011 & 141 & 3 & 2.1\% & 2020 & 72 & 6 & 8.3\% \\
2012 & 147 & 7 & 4.8\% & 2021 & 111 & 9 & 8.1\% \\
2013 & 126 & 7 & 5.6\% & 2022 & 87 & 7 & 8.0\% \\
2014 & 174 & 13 & 7.5\% & 2023 & 118 & 13 & 11.0\% \\
2015 & 188 & 13 & 6.9\% & 2024 & 123 & 14 & 11.4\% \\
2016 & 131 & 8 & 6.1\% & 2025 & 107 & 16 & 15.0\% \\
2017 & 157 & 6 & 3.8\% & All & 2,332 & 155 & 6.6\% \\
\bottomrule
\end{tabular}
\end{table}

\section{Project Data Sphere: a seeding estimate of low-report flag sensitivity}\label{s:pds}

\textit{Purpose.} This exercise applies the seeding procedure of Section~\ref{s:managerial} to real site-level adverse-event data in order to gauge the sensitivity $\psi_0$ of a low-report flag. It does not test the model, observes no monitoring design, and changes no parameter of the calibrated model.

\textit{Data.} We use de-identified patient-level data from the comparator arms of four multicenter oncology trials shared through Project Data Sphere \citep{pdsdata}: three Amgen colorectal-cancer trials (data sets 262, 263 and 264; sites identified by the site number) and one Eli Lilly non-small-cell lung cancer trial (data set 272; the site number is blank, so sites are identified by investigator). An adverse event is a row of the adverse-event file with a non-empty preferred term; patients without such a row count as zero. Trial characteristics are in Table~\ref{tab:pds}. There is no common exposure variable, so rates are per patient.

\textit{Flag and seeding.} Among sites with at least three patients, let site $j$ have $n_j$ patients and $A_j$ reported events, and let $r=\sum_jA_j/\sum_jn_j$. The flag fires if the Poisson lower-tail probability $\Pr(X\le A_j)$ with mean $rn_j$ is at or below a cut-off chosen so that 5\% of sites are flagged on the unaltered data (ties raise the realized rate to 5.1--6.0\%). For each site separately, we delete each of its events independently with probability $\delta\in\{0.05,0.2,0.5\}$, keep $r$ and the cut-off fixed, and recompute its flag (200 replications). The estimate $\hat\psi(\delta)$ is the average over sites of the increase in flag probability divided by $\delta$. The procedure and five predictions were preregistered before site-level event counts were computed (seed 20261218, not a date).

\textit{Results.} Site event counts are strongly overdispersed relative to the Poisson benchmark (dispersion index 28--104), so the flag fires mainly at extreme sites. At $\delta=0.05$, $\hat\psi$ ranges from 0.08 to 0.34 (0.06 to 0.23 when sites with fewer than three patients, which the flag cannot reach, count as zero). The estimate is concentrated at large sites: at $\delta=0.2$, it is 0.16--1.18 at sites with at least ten patients and below 0.05 at sites with three to nine patients in three of the four trials. Two of the five predictions held (overdispersion; higher sensitivity at large sites). Three failed: the marginal estimate exceeded 0.30 in one trial and 0.22 in two, and in one trial $\hat\psi(0.5)$ was below $\hat\psi(0.05)$. In three trials $\hat\psi(\delta)$ is not monotone in $\delta$, because sites just above the cut-off flip after small deletions; values above one at large sites reflect the same threshold effect. The estimates depend on the flag rule, on the comparator-arm restriction, which roughly halves enrollment per site, and on random deletion, and they are noisy at the scale of individual trials.

\begin{table}[ht]
\centering
\caption{Seeding estimates of the sensitivity of a peer-relative low-adverse-event flag (Project Data Sphere comparator arms; cut-off set to flag 5\% of sites on unaltered data, realized 5.1--6.0\% because of ties).}\label{tab:pds}
\small
\begin{tabular}{lcccc}
\toprule
Data set & 262 & 263 & 264 & 272 \\
\midrule
Sites (with $\ge 3$ patients) & 146 (108) & 151 (112) & 89 (78) & 146 (67) \\
Patients & 842 & 946 & 935 & 549 \\
Adverse events per patient & 35.0 & 15.8 & 24.5 & 11.1 \\
Dispersion index & 60.9 & 50.0 & 104.2 & 28.2 \\
$\hat\psi(0.05)$ & 0.084 & 0.167 & 0.256 & 0.336 \\
$\hat\psi(0.2)$ & 0.227 & 0.094 & 0.096 & 0.247 \\
$\hat\psi(0.5)$ & 0.480 & 0.185 & 0.317 & 0.275 \\
$\hat\psi(0.2)$, sites with 3--9 patients & 0.216 & 0.008 & 0.027 & 0.044 \\
$\hat\psi(0.2)$, sites with $\ge 10$ patients & 0.267 & 0.337 & 0.162 & 1.179 \\
\bottomrule
\end{tabular}
\end{table}

\textit{Acknowledgment.} This publication is based on research using information obtained from www.projectdatasphere.org, which is maintained by Project Data Sphere. Neither Project Data Sphere nor the owner(s) of any information from the web site have contributed to, approved or are in any way responsible for the contents of this publication.

\section{A fourth moment: detected under-reporting}\label{s:moment4}

None of the three calibration moments involves under-reporting. As a fourth moment we use the FDA citation share of Section~\ref{s:msha}: 6.6\% of inspections with at least one citation of investigator obligations included one for failing to report adverse events. We read an inspection with an obligation citation as a normal-state escalation and an adverse-event citation as an escalation that comes with SDV-detected under-reporting. The model counterpart at the status-quo design is
\[
x=\frac{v_L\min\{s\,u\,g_L,\ f\}}{P},\qquad f=\min\{1,s\,u(\eta+g_L)\},
\]
with $P$ the normal-state escalation probability and $(e_L,g_L)$ the fine-grid equilibrium policy. The preregistration, written before any computation, set the band $[0.03,0.12]$ (robustness band $[0.02,0.20]$) and predicted: (P1) 5--30\% of the 600 vectors meet it; (P2) at least 80\% of those have $k_L>0$; (P3) status-quo backfire among them is 5--30\%; (P4) no cell with $w>0$ and $k_L\le 0$ backfires among them; (P5) the interquartile range of $\log c_g$ narrows. No new equilibria were computed; the moment restricts the existing calibrated set and is not a fresh acceptance run.

The model predicts far less detected under-reporting than the FDA data: $x>0$ in 28.2\% of vectors, with median 0.008 among them. Only 8 vectors (1.3\%) meet the band (P1 failed). All 8 have $k_L>0$ (P2 held), with cheap under-reporting (median $c_g$ 0.05 against 0.12), weak flags (median $\psi_0$ 0.07 against 0.19) and sensitive indicators (median $q_0$ 0.30 against 0.20). Escalation backfires at the status quo in 6 of them (P3 failed, in the direction of more backfire). No cell with $k_L\le 0$ backfires (P4 held), and the spread of $\log c_g$ narrows (0.27 against 0.82; P5 held). In the robustness band, 20 vectors qualify, all with $k_L>0$; status-quo backfire is 40\% at $w=0.5$ and 60\% at $w=1$, and the threshold again holds. The samples are small, the mapping is crude, and inspections are partly for cause; a minority of sites that under-report heavily, which a homogeneous model cannot represent, could produce the FDA share. The exercise nevertheless shows that the backfire frequencies of Table~\ref{tab:backfire} are not robust to taking the observed rate of under-reporting at face value, whereas the threshold is.

\section{The seeding procedure in detail}\label{s:seed}

Because $k_0$ is a derivative at zero under-reporting, it can be estimated by a seeding experiment on historical data, without observing any actual under-reporting:
\begin{enumerate}[(i)]
\item Take the site-level data of completed trials monitored under the design in question, and for each site record whether the escalation trigger fired.
\item For a small fraction $\delta$ (for example 5\%), delete at random that share of one site's reported events from the indicator inputs, holding the other sites' reports fixed so that peer-relative indicators keep their benchmark, and mark the deleted events as unreported in the source records that SDV would sample; repeat site by site, or for small random subsets of sites.
\item Recompute, for each site, the probability that the trigger fires: the KRI is recalculated from the thinned reports, including any low-report flag, and SDV detection is simulated from the monitoring plan's visit rate and sampling depth.
\item Estimate $\hat k_0=-[\hat T(\delta)-\hat T(0)]/\delta$, where $\hat T(\delta)$ is the average firing probability, and repeat for two or three values of $\delta$ to check that the slope is stable near zero.
\end{enumerate}
A positive $\hat k_0$ means that, at the margin, under-reporting lowers the chance of escalation, so the design is in the under-reporting region whatever its average detection rates. The test is one-sided: it can detect under-reporting but cannot certify safety, because a nonpositive $\hat k_0$ does not rule out a trigger that falls with under-reporting at larger amounts (Theorem~\ref{t:sign}(a) requires the trigger to be nondecreasing over the whole range); repeating step (ii) with larger deletions probes this, but only over the amounts tried. Its SDV component is simulated from the monitoring plan, so the estimate is partly model-based. The same procedure handles several indicators and nonlinear detection at once, because it differentiates the trigger as actually computed. Its main limitation is that random deletion may not mimic how a site would choose which events to leave unreported; deleting the events least likely to be sampled by SDV gives a conservative variant, in the sense that it is biased toward finding $\hat k_0>0$.

\section{Supplementary discussion}\label{s:extra}

\textit{Harm that scales with residual problems.} If the harm of unreported problems instead scales with residual problems, $A=A_0u(1+hg)$, Theorems~\ref{t:sign} and \ref{t:safe} and Proposition~\ref{p:paradox} are unchanged, because they concern behavior or harm at $g=0$; Proposition~\ref{p:underrep} changes only by the factor $u$ on its first term; Proposition~\ref{p:value} and Corollary~\ref{c:entry} are unchanged, because they are evaluated at $(e,g)=(0,0)$, where $u=1$ and $g=0$; and effort then never raises harm, so the caveat after Proposition~\ref{p:underrep} disappears. The worst-case design results of E-Companion~\ref{s:pfdesign} rest on a harm identity (Lemma~\ref{l:global}) derived for the base specification, which would change under the alternative.

\textit{Depth, weight and the full value of escalation.} With $\mathcal{B}=\theta^2a/c_e-hk/c_g$ as in Section~\ref{s:backfire}, heavier KRI weight gives $\partial\mathcal{B}/\partial w=q_0\theta^2/c_e-h(q_0-\psi_0)/c_g$, negative when under-reporting is cheap or harmful relative to effort. The full value $V_{\mathrm{fix}}(0^+)=(1-\pi_0)A_0\mathcal{B}$ need not rise with depth, because $A_0$ and $1-\pi_0$ fall with it (E-Companion~\ref{s:pf3} gives the condition and an example), so we claim complementarity only for the bracket.

\textit{Condition \eqref{e:detect} in the calibrated model.} Its sufficient form compares the extra harm of a site that conceals every problem but works fully, $h-\theta$, scaled by the return rate and the share not verified routinely, with the extra verification that escalation buys, $a(\bar v-v_L)s$. At the status-quo depth, \eqref{e:detect} holds in 83\% of the parameter sets with $k>0$ when $w=0.5$ and in 84\% when $w=1$ (25\% and 37\% of all sets), and its sufficient form in 81\% and 82\% (25\% and 36\% of all sets). Without it, escalation can be worth its cost in under-reporting: either concealment adds less harm than the effort escalation induces removes, or, when escalated sites stay escalated long, escalated visits clean them directly. For a consequence attached to escalation (Proposition~\ref{p:design}), a known cost of under-reporting can make the exact rule fail, and a consequence added on top of an irreducible visit burden can lower worst-case harm (Remark~\ref{r:irreducible}).

\textit{The planner comparison.} The mechanical planner left residual harm at least 5\% above the optimum in 81\% of cases. The subgroup medians of the main text (18\% and 32\%) do not decompose the loss into an effort and an under-reporting channel. The mechanical planner freezes all four state-specific policies, including escalated-state behavior. With $v_H$ extended to 1.5 ($v_Hs\le 1$), it under-provisions capacity in 87\% of cases. In 5.5\% of cases its design exceeded the budget once sites re-equilibrated; such designs are scored at realized harm without penalty, which favors the mechanical planner.

\section{Research record}\label{s:record}

This section collects in one place the choices made after seeing results and the predictions that failed; details are in the sections cited.

\textit{A specification adopted after earlier runs.} The main detection specification of the calibrated model, in which detection of under-reporting scales with residual problems and a low-report flag is present, was adopted after two runs of an earlier specification had been seen. Status-quo backfire was 30--40\% under the earlier specification and is 3.7--5.5\% under the main one (E-Companion~\ref{s:calibdetail}, run history; E-Companion~\ref{s:robust}). For this reason the paper emphasizes the threshold, not the frequency of backfire.

\textit{Predictions written after an intermediate check.} The fine-grid re-run of the calibrated experiments was preregistered after a check of 150 cells had shown that the coarse grid missed small amounts of under-reporting (E-Companion~\ref{s:calibdetail}, preregistration).

\textit{Failed predictions.} Two preregistered numerical checks of Theorem~\ref{t:sign} for general detection failed; a diagnosis made afterwards attributes the failures to grid classification and is labeled as such (E-Companion~\ref{s:checks}). All three preregistered predictions of the MSHA test failed (E-Companion~\ref{s:mshadetail}). Of the five preregistered predictions of the Project Data Sphere seeding analysis, the two qualitative ones held and the three numerical ones failed (E-Companion~\ref{s:pds}). In the checks of Propositions~\ref{p:peer} and \ref{p:hetero} and Remark~\ref{r:caplimit}, four of twelve predictions failed, including the prediction that under-reporting equilibria persist under smooth peer flags; in the fourth calibration moment, two of five failed (E-Companion~\ref{s:pfpeer} and \ref{s:moment4}).

\textit{Other deviations.} The first execution of the MSHA test stopped on a column name, which was the only change (E-Companion~\ref{s:mshadetail}). The rise in the FDA adverse-event citation share, found by a preregistered comparison, is not a step at the date the comparison was built around (E-Companion~\ref{s:fda}).

\section{The threshold in the dynamic model}\label{s:dynthr}

Let $V_L$ and $V_H$ denote a site's equilibrium expected discounted costs in the normal and escalated states, let $P(e,g)$ be the probability that a normal-state site is escalated in a period, and let $(e_L,g_L)$ denote the site's normal-state effort and under-reporting. By the Bellman equation, a normal-state site chooses $(e,g)$ to minimize
\[
\frac{c_e}{2}e^2+\frac{c_g}{2}g^2+0.9\,(V_H-V_L)\,P(e,g)
\]
plus terms that do not depend on $(e,g)$. This is problem \eqref{e:site} with escalation strength $\lambda=0.9(V_H-V_L)$ and trigger $P$ in place of $d$.

\begin{proposition}[Under-reporting in the dynamic model]\label{p:dynamic}
Suppose $v_H>v_L$, $b>0$, and the choice set is common to both states. Then $V_H>V_L$ in every equilibrium. (a) If $P(e,\cdot)$ is nondecreasing on $[0,1]$ for every $e$, then every optimal normal-state policy has $g_L=0$; this holds for any such choice set that contains $g=0$ for each feasible $e$, including the grids used in the computations. (b) If choices are continuous and the right derivative $\partial P/\partial g\,(e,0)$ is negative for every $e$, then every optimal normal-state policy has $g_L>0$.
\end{proposition}

The proof (E-Companion~\ref{s:pfdyn}) first shows that escalation is costly to the site, $V_H>V_L$, by comparing the normal-state value with the value of copying the escalated-state action, and then repeats the argument of Theorem~\ref{t:sign} for the one-period problem. Proposition~\ref{p:dynamic} is stated in terms of the trigger $P$, not of $k_L$. Part (a) needs $P$ to be nondecreasing in $g$ on the whole interval, which $k_L\le 0$ does not imply on its own; part (b) needs continuous choices, so on a finite grid it holds only approximately. In our specification, and before probabilities are capped at one,
\[
\frac{\partial P}{\partial g}(e,0)=-u\Big[k_L+v_Ls\,w\,u\big(q_0-\eta(q_0-\psi_0)\big)\Big],\qquad k_L=w(q_0-\psi_0)-v_Ls,
\]
so the marginal incentive to under-report equals $u\,k_L$ up to a term proportional to the product of two per-period probabilities, $v_Ls$ and $w$. This explains why $k_L$ separates the cells so sharply in Figure~\ref{fig:kL}. Let $k_0^{\mathrm{dyn}}=-u^{-1}\partial P/\partial g\,(e_L,0)$ be the exact marginal incentive at the equilibrium normal-state effort, including probability caps. In the fine-grid run, every one of the 2,244 cells with $w>0$ and $k_0^{\mathrm{dyn}}\le 0$ had zero under-reporting and no backfire, under-reporting occurred in 93.3\% of the 1,356 cells with $k_0^{\mathrm{dyn}}>0$, and the signs of $k_0^{\mathrm{dyn}}$ and $k_L$ differed in 1.6\% of cells, all with $k_L\in(-0.024,0]$ and $k_0^{\mathrm{dyn}}>0$. At $v_H=0.6$, $V_H-V_L$ was at least 0.027 in every cell, as Proposition~\ref{p:dynamic} requires. The harm results do not extend in the same way. Total harm depends on the policies in both states and on the stationary distribution, and $V_H-V_L$ itself moves with the design, so the sign of $\mathrm{d}H/\mathrm{d}\lambda$ is a comparative-statics property of a fixed point rather than of a one-period problem. For this reason we establish Theorem~\ref{t:safe} and Proposition~\ref{p:value} in the reduced form and verify their dynamic counterparts numerically.

\section{Proof of Proposition~\ref{p:dynamic}}\label{s:pfdyn}

\textit{Escalation is costly: $V_H>V_L$.} Let $\alpha_H=(e_H,g_H)$ be an optimal escalated-state action, $R_H$ the return probability under it, and $P_H$ the normal-state escalation probability that the same action would have in the normal state. Write $C(\cdot)$ for the effort and under-reporting cost, $b_j=b\,v_j(1+\gamma_bs)$ for the visit burden in state $j$, and $x=V_H-V_L$. The escalated-state Bellman equation gives $V_H=C(\alpha_H)+b_H+0.9[R_HV_L+(1-R_H)V_H]$. Because the two states share the choice set, $\alpha_H$ is feasible in the normal state, so $V_L\le C(\alpha_H)+b_L+0.9[P_HV_H+(1-P_H)V_L]$. Subtracting,
\[
x\ \ge\ b_H-b_L+0.9\,x\,(1-R_H-P_H),\qquad\text{so}\qquad x\,\big[1-0.9(1-R_H-P_H)\big]\ \ge\ b(v_H-v_L)(1+\gamma_bs)>0.
\]
Since $R_H,P_H\in[0,1]$, $1-R_H-P_H\le 1$ and the bracket is at least $0.1>0$. Hence $x>0$.

Fix the equilibrium continuation values $V_L,V_H$ and write $\Lambda=0.9(V_H-V_L)>0$. By the Bellman equation, every optimal normal-state action minimizes $Q(e,g)=c_ee^2/2+c_gg^2/2+\Lambda P(e,g)$ over the choice set, since the visit burden and $0.9V_L$ do not depend on $(e,g)$.

(a) Take any feasible $(e,g)$ with $g>0$; by assumption $(e,0)$ is feasible. Then $Q(e,0)-Q(e,g)=-c_gg^2/2+\Lambda[P(e,0)-P(e,g)]<0$, because $c_g>0$, $\Lambda>0$ and $P(e,\cdot)$ is nondecreasing. So no action with $g>0$ is optimal.

(b) With continuous choices, for any $e$ the right derivative of $Q(e,\cdot)$ at $g=0$ is $\Lambda\,\partial P/\partial g\,(e,0)<0$, so $(e,0)$ is not optimal for any $e$.

\textit{The marginal.} With $f=s\,u(\eta+g)$ and $\chi=u[q_0(1-g)+\psi_0g]$ below their caps, $P=1-(1-v_Lf)(1-w\chi)$ and
\[
\frac{\partial P}{\partial g}=v_L\,\frac{\partial f}{\partial g}(1-w\chi)+(1-v_Lf)\,w\,\frac{\partial \chi}{\partial g}.
\]
At $g=0$, $\partial f/\partial g=su$, $\chi=uq_0$, $f=su\eta$ and $\partial\chi/\partial g=-u(q_0-\psi_0)$, which gives the expression in E-Companion~\ref{s:dynthr}. \hfill$\square$

If $f$ is at its cap of one at $g=0$, or $\chi$ strictly exceeds it before capping ($uq_0>1$), the corresponding right derivative in $g$ is zero and the term drops out; at the exact boundary $uq_0=1$ with $q_0>\psi_0$, the right derivative of $\chi$ is still $-u(q_0-\psi_0)$. In particular, when SDV detection is saturated ($su\eta\ge 1$) and $q_0>\psi_0$, the trigger falls in $g$ whatever the value of $k_L$. Since $u\le 1$ and $\eta\le 2$ in the calibration, saturation at $g=0$ requires $s\eta\ge 1$, which among the experimental depths can occur only at $s=0.5$ with $\eta$ at its upper bound and zero effort.

\textit{Numerical counterpart.} In the preregistered fine-grid run, $V_H-V_L$ was positive at the $v_H=0.6$ design in all 5,400 cells of Table~\ref{tab:backfire}, with minimum 0.027, as the first part of the proof requires. The proof uses that the two states share the choice set and cost function and that $b>0$; any discount factor below one would do.

\end{document}